%% file: ex_article_appendix.tex
\documentclass[final,onefignum,onetabnum]{siamart251104}
\input{ex_shared}
\usepackage{graphicx} 
\usepackage{multirow} 

\ifpdf
\hypersetup{
  pdftitle={Randomized Tucker Tensor Train Decompositions Using Singular Value Decomposition for High-Dimensional Tensors},
  pdfauthor={Zuojie Yu, Maolin Che, Wensheng Jia}
}
\fi

\myexternaldocument{ex_supplement}

\begin{document}

\maketitle
\crefname{example}{Example}{Examples}
\crefalias{example}{example}

\begin{abstract}
 In low-rank tensor decomposition of high-dimensional data, Tucker Tensor Train (T3) decomposition integrates Tucker and Tensor Train decompositions, simultaneously characterizing multi-mode interactions and chain-like low-rank structures. This paper proposes accelerating the T3 decomposition algorithm via randomization and a hierarchical hybrid strategy with deterministic fallback. Unlike independent randomization applied separately in each mode, the randomization is uniformly embedded into the alternating Tucker and Tensor Train steps, accompanied by a hierarchical hybrid strategy with deterministic fallback. Experimental results demonstrate that, compared with the deterministic T3-SVD, the randomized T3-rSVD achieves significant speedup while maintaining comparable reconstruction accuracy.
\end{abstract}



\section{Introduction}
With the rapid growth of large-scale data, the processing and analysis of high-dimensional data have become central challenges in scientific computing and machine learning. Tensors, as high-dimensional generalizations of vectors and matrices, provide a natural mathematical framework for representing and analyzing multidimensional data. However, the number of tensor elements grows exponentially with the dimension, and the “curse of dimensionality” causes traditional numerical methods to face enormous computational and storage pressure in high-dimensional scenarios. In recent years, matrix factorization tools such as the singular value decomposition (SVD) and the QR decomposition have been generalized to higher-order tensors to compute low-rank representations, such as the Tucker and Tensor Train (TT) decompositions. By exploiting the intrinsic low-rank structure of the data, these methods effectively alleviate the curse of dimensionality.

Two of the most representative approaches are Tensor Train (TT) decomposition \cite{Oseledets2011} and Tucker decomposition \cite{Tucker1966}. TT decomposition represents a higher-order tensor as a sequence of contractions of third-order core tensors, whose storage grows linearly with the tensor order, making it particularly suitable for representing ultra-high-dimensional problems \cite{Oseledets2009}. The theoretical foundation and practical utility of the TT decomposition are supported by key algorithmic developments, such as the TT-SVD, PSTT and TT-rounding algorithms \cite{Oseledets2011,Che2026,shi_parallel_2023}, as well as randomized algorithms for internal rank truncation \cite{AlDaas2023}. Consequently, TT decomposition has been widely applied in numerous fields \cite{Dolgov2014,Bonizzoni2016,Q.xie2025,Kazeev2013}. Tucker decomposition decomposes a tensor into the product of a core tensor and factor matrices in each mode, and can effectively capture the interactions among different modes; however, the size of its core tensor grows exponentially with the number of modes. Many scholars have developed deterministic algorithms for tensor approximation, including HOSVD, HOOI and sequentially-truncated HOSVD (ST-HOSVD) \cite{DeLathauwer2000,Vannieuwenhoven2012,de_lathauwer_best_2000}. Optimization techniques on Riemannian manifolds \cite{ishteva_best_2011,savas_quasi-newton_2010} and other systematic Tucker decomposition solvers have also been extensively investigated \cite{Khoromskij2009}. To cope with large-scale high-dimensional tensors, randomized tensor decomposition methods have attracted considerable attention. A common strategy is to replace the deterministic range finder with random projections, yielding randomized variants of T-HOSVD and ST-HOSVD \cite{minster_randomized_2020,pearce_randomized_2026}. For tensors provided in a streaming fashion, incremental randomized Tucker approximation methods have also been developed \cite{sun_low_rank_2020}. When the singular values of the mode unfoldings decay slowly, incorporating a power scheme into the random projection significantly improves the accuracy of the estimated subspace, and rigorous probabilistic error bounds have been established \cite{Che2020}. To handle cases where the multilinear or TT ranks are unknown, adaptive randomized algorithms have been proposed \cite{Che2019}. More recently, randomized T-HOSVD and ST-HOSVD variants have been constructed via approximate matrix multiplication \cite{che_efficient_2025}, alongside efficient randomized algorithms for Tensor Train approximation \cite{Che2026}. Tucker decomposition has likewise found extensive applications across various domains \cite{Costantini2008,Symeonidis2008,Omberg2007}.

The Tucker Tensor Train (T3) decomposition \cite{alger2026tuckertensortraintaylor} combines the advantages of these two methods. It constructs a low-rank representation of the tensor, achieving efficient dimensionality reduction while maintaining a strong representation capability. In early work, Oseledets and Tyrtyshnikov \cite{Oseledets2009} pointed out the connection between TT and Tucker while proposing the TT decomposition. In 2010, Grasedyck \cite{Grasedyck2010} proposed the hierarchical Tucker decomposition, which represents tensors in a tree structure and theoretically unifies multiple tensor formats, thereby laying a theoretical foundation for the development of T3-SVD decomposition. The T3-SVD algorithm \cite{alger2026tuckertensortraintaylor} constructs the T3 decomposition by alternately performing HOSVD and TT-SVD, effectively resolving the problem of exponential growth of the core tensor in Tucker decomposition.

Randomized algorithms have been developed separately for Tucker and TT decompositions; randomized Tucker methods approximate the dominant column spaces of mode unfoldings via random projections, while randomized TT methods apply randomized matrix approximation to the successive unfoldings arising in TT decomposition. These methods accelerate their respective procedures but do not address the cost induced by the two-level structure of the Tucker Tensor Train (T3) decomposition, whose Tucker reduction and subsequent TT decomposition of the Tucker core both require matrix factorizations. Randomizing only one stage therefore cannot yield a unified randomized T3-SVD procedure.

To address this, we incorporate randomized SVD (rSVD) with random projections and power iterations into both stages, yielding the T3-rSVD algorithm, which reduces the cost of the dominant matrix factorizations while preserving the two-level Tucker–TT representation. We further establish single step and overall Frobenius norm error bounds, and design a hierarchical hybrid strategy with deterministic fallback that switches to deterministic truncated SVD when randomization is not computationally advantageous, thereby avoiding unnecessary sketching and orthogonalization overhead. The contribution is thus not a new randomized matrix SVD technique, but a unified randomized implementation of the two-stage T3-SVD framework, together with its error analysis and this hierarchical deterministic fallback strategy.

The main contributions of this paper are as follows:
\begin{enumerate}
\item We develop T3-rSVD by incorporating randomized SVD with power iteration into both the Tucker reduction and the TT decomposition of the Tucker core, rather than randomizing only one of these stages;
\item We establish single-step error estimates for the randomized matrix approximations and derive an overall Frobenius-norm error estimate for the resulting T3 approximation;
\item We design a hierarchical deterministic fallback strategy that selects between randomized and deterministic truncated SVD according to the dimensions of the local matrix and the target rank, avoiding randomization when its computational overhead is not advantageous.
;
\item We investigate the reconstruction accuracy, computational efficiency, parameter sensitivity, and effectiveness of the fallback strategy on smooth tensors, noisy low-rank tensors, and random tensors.
\end{enumerate}

The paper is organized as follows. The preliminaries are given in \cref{sec:Preliminaries}, including basic notation, fundamental tensor operations, and the definitions and properties of Tucker decomposition and TT decomposition. \cref{sec:Deterministic T3-SVD Algorithm} describes in detail the algorithmic steps of deterministic T3-SVD and provides the corresponding error analysis. \cref{sec:The Randomized T3-rSVD Algorithm} presents the randomized T3-rSVD algorithm. It details the hierarchical deterministic fallback strategy, provides the error decomposition, and analyzes the computational complexity of both deterministic T3-SVD and randomized T3-rSVD. \cref{sec:Numerical Experiments} reports three numerical examples on low-rank tensors, which verify the selection of the parameters $p$ and $q$ and the scaling behavior of the algorithm, analyze the error and runtime with respect to different truncation ranks under various noise levels, and evaluate the performance of the hybrid fallback strategy in balancing computational efficiency and approximation accuracy. \cref{sec:conclusion} concludes the paper and discusses future work.

\section{Preliminaries}
\label{sec:Preliminaries}
In this section, we introduce the required notation conventions and preliminaries.
This paper adopts the following notation conventions: scalars are denoted by lowercase italic letters, such as $a,b,x,y$; vectors are denoted by lowercase bold letters, such as $\mathbf{a},\mathbf{b},\mathbf{x},\mathbf{y}$; matrices are denoted by uppercase bold letters, such as $\mathbf{A},\mathbf{B},\mathbf{X},\mathbf{Y}$, with the transpose of a matrix denoted by $\mathbf{A}^T$ and the identity matrix denoted by $\mathbf{I}_n \in \mathbb{R}^{n \times n}$. The generalized form of vectors and matrices is called a tensor, denoted by calligraphic letters, such as $\mathcal{A} \in \mathbb{R}^{I_1 \times I_2 \times \cdots \times I_N}$, and all elements of a tensor are denoted by $\mathcal{A}(i_1,i_2,\ldots,i_N)\in \mathbb{R}$, where $i_n = 1,2,...,I_n$, $n=1,2,...,N$. The Frobenius norm is denoted by $\|\cdot\|_F$, and the spectral norm is denoted by $\|\cdot\|_2$.

We next recall the basic tensor operations used in this paper. The Frobenius norm \cite{HornJohnson2013} of a tensor $\mathcal{A} \in \mathbb{R}^{I_1 \times I_2 \times \cdots \times I_N}$ is defined as
\begin{equation}\label{eq:frobenius norm}
\|\mathcal{A}\|_F = \sqrt{\sum_{i_1=1}^{I_1}\sum_{i_2=1}^{I_2}\cdots\sum_{i_N=1}^{I_N} \mathcal{A}(i_1,i_2,\ldots,i_N)^2}.
\end{equation}

The inner product \cite{Kolda2009} of two tensors of the same order $\mathcal{A}, \mathcal{B} \in \mathbb{R}^{I_1 \times \cdots \times I_N}$ is defined as
\begin{equation}
\langle \mathcal{A}, \mathcal{B} \rangle = \sum_{i_1=1}^{I_1}\cdots\sum_{i_N=1}^{I_N} \mathcal{A}(i_1,\ldots,i_N)\mathcal{B}(i_1,\ldots,i_N).
\end{equation}
clearly, $\|\mathcal{A}\|_F = \sqrt{\langle \mathcal{A}, \mathcal{A} \rangle}$.

The mode-$n$ product \cite{Clarkson2017,Che2026} of a tensor $\mathcal{A} \in \mathbb{R}^{I_1 \times I_2 \times \cdots \times I_N}$ with a matrix $\mathbf{U} \in \mathbb{R}^{J \times I_n}$ is denoted by $\mathcal{B} = \mathcal{A} \times_n \mathbf{U} \in \mathbb{R}^{I_1 \times \cdots \times I_{n-1} \times J \times I_{n+1} \times \cdots \times I_N}$, whose elements are defined as
\begin{equation}
\mathcal{B}(i_1,\ldots,i_{n-1},j,i_{n+1},\ldots,i_N) = \sum_{i_n=1}^{I_n} \mathcal{A}(i_1,\ldots,i_n,\ldots,i_N) \cdot \mathbf{U}(j,i_n).
\end{equation}
where $n=1,2,...,N$.

For any given tensor $\mathcal{A} \in \mathbb{R}^{I_1 \times \cdots \times I_N}$ and matrices $\mathbf{F}\in \mathbb{R}^{J_n\times I_n}$, $\mathbf{G}\in \mathbb{R}^{J_m\times I_m}$, and $\mathbf{H}\in \mathbb{R}^{J^{'}_n\times I_n}$, we have
\begin{equation}
{\mathcal{A}\times_n\mathbf{F}}\times_m\mathbf{G}={\mathcal{A}\times_n\mathbf{G}}\times_m\mathbf{F}=\mathcal{A}\times_n\mathbf{F}\times_m\mathbf{G},\qquad{\mathcal{A}\times_n\mathbf{F}}\times_n\mathbf{H}=\mathcal{A}\times_n(\mathbf{H}\cdot \mathbf{F}).
\end{equation}

Similarly, for two tensors $\mathcal{A}\in \mathbb{R}^{I_1\times I_2\times \cdots \times I_N}$ and $\mathcal{B}\in \mathbb{R}^{I_1\times I_2\times \cdots \times I_M}$, their mode-$(m,n)$ product \cite{Halko2011,Che2026} is denoted by $\mathcal{C}=\mathcal{A}\times^{m}_n\mathcal{B}$, where $I_n=I_m$, and satisfies
\begin{equation}
\begin{split}
&\mathcal{C}(i_1,\ldots,i_{n-1},i_{n+1},\ldots,i_N,j_1,\ldots,j_{m-1},j_{m+1},\ldots ,j_M)
\\&= \sum_{i_n=1}^{I_n} \mathcal{A}(i_1,\ldots,i_{n-1},i_{n+1},\ldots,i_N) \cdot \mathcal{B}(j_1,\ldots,j_{m-1},j_{m+1},\ldots,j_M). 
\end{split}
\end{equation}

The Kronecker product \cite{Smilde1994} $\mathbf{A} \otimes \mathbf{B} \in \mathbb{R}^{I_1 I_2 \times J_1 J_2}$ of matrices $\mathbf{A} \in \mathbb{R}^{I_1 \times J_1}$ and $\mathbf{B} \in \mathbb{R}^{I_2 \times J_2}$ is defined as
\begin{equation}
\mathbf{A} \otimes \mathbf{B} = \begin{bmatrix}
a_{11}\mathbf{B} & a_{12}\mathbf{B} & \cdots & a_{1J_1}\mathbf{B} \\
a_{21}\mathbf{B} & a_{22}\mathbf{B} & \cdots & a_{2J_1}\mathbf{B} \\
\vdots & \vdots & \ddots & \vdots \\
a_{I_1 1}\mathbf{B} & a_{I_1 2}\mathbf{B} & \cdots & a_{I_1 J_1}\mathbf{B}
\end{bmatrix}.
\end{equation}

\subsection{Matrix Unfolding and Matricization}

One of the core operations in tensor decomposition is to convert a tensor into matrix form so as to apply matrix decomposition tools. The following are two ways of converting a tensor into a matrix.

The $i$-th matrix unfolding \cite{Oseledets2011} of a tensor $\mathcal{T} \in \mathbb{R}^{I_1 \times I_2 \times \cdots \times I_N}$ is denoted by $\mathbf{T}_{[i]} \in \mathbb{R}^{(I_1 I_2 \cdots I_i) \times (I_{i+1} I_{i+2} \cdots I_N)}$; matrix unfolding merges the first $i$ modes of the tensor into a row index and the last $N-i$ modes into a column index.

The $i$-th matricization \cite{elden_newtongrassmann_2009} of a tensor $\mathcal{T} \in \mathbb{R}^{I_1 \times \cdots \times I_N}$ is denoted by $\mathbf{T}_{(i)} \in \mathbb{R}^{I_i \times (I_1 \cdots I_{i-1} I_{i+1} \cdots I_N)}$, taking the $i$-th mode as the row index and merging the remaining $N-1$ modes into the column index.

\begin{lemma}\label{lem:unfolding_kronecker}
	The relation between the matrix unfolding and the Kronecker product for a tensor $\mathcal{T} \in \mathbb{R}^{I_1 \times \cdots \times I_N}$ is established as follows \cite{Kolda2009,alger2026tuckertensortraintaylor}. Let $\mathbf{U}_i \in \mathbb{R}^{I_i \times \mu_i}$ ($i=1,\ldots,N$) be matrices. Define the tensor $\mathcal{K} \in \mathbb{R}^{\mu_1 \times \cdots \times \mu_N}$ by the mode-$n$ products
	\begin{equation}
		\mathcal{K} = \mathcal{T} \times_1 \mathbf{U}_1^T \times_2 \mathbf{U}_2^T \cdots \times_N \mathbf{U}_N^T.
	\end{equation}
	Then, the $i$-th matrix unfolding of $\mathcal{T}$ satisfies
	\begin{equation}
		\mathbf{K}_{[i]} = (\mathbf{U}_1 \otimes \cdots \otimes \mathbf{U}_i)^T \mathbf{T}_{[i]} (\mathbf{U}_{i+1} \otimes \cdots \otimes \mathbf{U}_N).
	\end{equation}
\end{lemma}

\subsection{Singular Value Decomposition (SVD)}

Any matrix $\mathbf{A} \in \mathbb{R}^{m \times n}$ can be decomposed as
$\mathbf{A} = \mathbf{U} \boldsymbol{\Sigma} \mathbf{V}^T$ ,
where $\mathbf{U} \in \mathbb{R}^{m \times n}$ has orthonormal columns and $\mathbf{V} \in \mathbb{R}^{n \times n}$ is an orthogonal matrix, $\boldsymbol{\Sigma} \in \mathbb{R}^{n\times n}$ is a diagonal matrix, and the diagonal entries $\sigma_1 \geq \sigma_2 \geq \cdots \geq \sigma_{\min(m,n)} \geq 0$ are called singular values \cite{DeLathauwer2000}.

\begin{theorem}[Eckart--Young theorem \cite{Eckart1936}]\label{thm:eckart_young}
For a matrix $\mathbf{A} \in \mathbb{R}^{m \times n}$, the best approximation of rank at most $k$ is $\mathbf{A}_k = \mathbf{U}_k \boldsymbol{\Sigma}_k \mathbf{V}_k^T$,
where $\mathbf{U}_k$, $\boldsymbol{\Sigma}_k$, and $\mathbf{V}_k$ consist of the left singular vectors, singular values, and right singular vectors corresponding to the $k$ largest singular values, respectively. Moreover,
\begin{equation}
\|\mathbf{A} - \mathbf{A}_k\|_F = \sqrt{\sum_{i=k+1}^{\min(m,n)} \sigma_i^2},
\end{equation}
\begin{equation}
\|\mathbf{A} - \mathbf{A}_k\|_2 = \sigma_{k+1}.
\end{equation}
\end{theorem}

\subsection{Tucker Decomposition}

The Tucker decomposition \cite{Grasedyck2010} of a tensor $\mathcal{T} \in \mathbb{R}^{I_1 \times I_2 \times \cdots \times I_N}$ takes the form
\begin{equation}
\mathcal{T} \approx \mathcal{K} \times_1 \mathbf{U}_1 \times_2 \mathbf{U}_2 \times_3 \cdots \times_N \mathbf{U}_N,
\end{equation}
where $\mathcal{K} \in \mathbb{R}^{\mu_1 \times \mu_2 \times \cdots \times \mu_N}$ is called the core tensor with $\mu_i<I_i$, $\mathbf{U}_i \in \mathbb{R}^{I_i \times \mu_i}$ is called the factor matrix or Tucker basis, and $\mu_i$ is called the Tucker rank of the $i$-th mode.

In element form, the Tucker decomposition can be written as
\begin{equation}
\mathcal{T}(i_1,\ldots,i_N) \approx \sum_{j_1=1}^{\mu_1}\cdots\sum_{j_N=1}^{\mu_N} \mathcal{K}(j_1,\ldots,j_N) \mathbf{U}_1(i_1,j_1)\cdots\mathbf{U}_N(i_N,j_N).
\end{equation}

\begin{theorem}[HOSVD \cite{DeLathauwer2000,Vannieuwenhoven2012}]
	\label{thm:hosvd}
	Let $\mathcal{T}\in
	\mathbb{R}^{I_1\times I_2\times\cdots\times I_N}$
	be an $N$-th order tensor. Perform the singular value
	decomposition (SVD) on each mode-$i$ matricization
	$\mathbf{T}_{(i)}$:
	\[
	\mathbf{T}_{(i)}
	=\mathbf{U}_i\boldsymbol{\Sigma}_i\mathbf{V}_i^T,
	\quad i=1,\ldots,N.
	\]
	Let $\mathbf{U}_i\in
	\mathbb{R}^{I_i\times\mu_i}$ consist of the first
	$\mu_i$ left singular vectors of $\mathbf{T}_{(i)}$.
	Then, the truncated HOSVD yields the Tucker
	approximation
	\begin{equation}
		\mathcal{T}\approx
		\mathcal{K}\times_1\mathbf{U}_1
		\times_2\cdots\times_N\mathbf{U}_N,
	\end{equation}
	where the core tensor is given by
	\begin{equation}
		\mathcal{K}
		=\mathcal{T}\times_1\mathbf{U}_1^T
		\times_2\cdots\times_N\mathbf{U}_N^T.
	\end{equation}
\end{theorem}

\subsection{Tensor Train Decomposition}
The TT decomposition \cite{Oseledets2011,Grasedyck2013} of a tensor $\mathcal{T} \in \mathbb{R}^{I_1 \times I_2 \times \cdots \times I_N}$ takes the form
\begin{equation}
\begin{split}
    &\mathcal{T}(i_1,i_2,\ldots,i_N) \approx \\
&\sum_{\alpha_0=1}^{\tau_0}\sum_{\alpha_1=1}^{\tau_1}\cdots\sum_{\alpha_{N-1}=1}^{\tau_{N-1}} \mathcal{G}_1(\alpha_0,i_1,\alpha_1)\mathcal{G}_2(\alpha_1,i_2,\alpha_2)\cdots\mathcal{G}_{N}(\alpha_{N-1},i_N,\alpha_N),
\end{split}
\end{equation}
and can also be expressed as
\begin{equation}
\mathcal{T}(i_1,i_2,\ldots,i_N) \approx \mathcal{G}_1\times^{1}_2 \mathcal{G}_2\times^{1}_3\cdots \times^{1}_3 \mathcal{G}_{N-1} \times^{1}_3 \mathcal{G}_N.
\end{equation}
where $\mathcal{G}_i \in \mathbb{R}^{\tau_{i-1} \times I_i \times \tau_i}$ is called a TT core, and $\tau_i$ is called the $i$-th TT rank, with $\tau_0 = \tau_N = 1$ and $i=0,1,\cdots ,N$.

\section{Deterministic T3-SVD Algorithm}
\label{sec:Deterministic T3-SVD Algorithm}
This section mainly introduces the deterministic Tucker Tensor Train singular value decomposition (T3-SVD). First, T3 decomposition combines the advantages of Tucker decomposition and Tensor Train decomposition. it converts the storage of the original Tucker core tensor, which grows exponentially with the tensor order, into linear growth with the tensor order through Tensor Train decomposition, while retaining the advantage of effectively capturing the interactions among different tensor modes. In addition, the Tucker Tensor Train decomposition representation is obtained by means of truncated SVD.

\subsection{T3 Decomposition and T3-SVD Algorithm}
The T3 decomposition of a tensor $\mathcal{T} \in \mathbb{R}^{I_1 \times I_2 \times \cdots \times I_N}$ is expressed as
\begin{equation}
\mathcal{T} \approx \mathcal{K} \times_1 \mathbf{U}_1 \times_2 \mathbf{U}_2 \times_3 \cdots \times_N \mathbf{U}_N,
\end{equation}
where $\mathcal{K} \in \mathbb{R}^{\mu_1 \times \mu_2 \times \cdots \times \mu_N }$ is the Tucker core, and $\mathcal{K}$ itself is stored in TT format:
\begin{equation}
\mathcal{K} \approx \mathcal{G}_1 \times_2^1 \mathcal{G}_2 \times_3^1 \cdots \times_{3}^1 \mathcal{G}_{N},
\end{equation}
where $\mu_i$ are the Tucker ranks, the TT ranks $\mathbf{\tau} = (\tau_0, \tau_1, \ldots, \tau_{N-1}, \tau_{N})$ satisfy $\tau_0 = \tau_{N} = 1$, $\mathcal{G}_i \in \mathbb{R}^{\tau_{i-1} \times \mu_i \times \tau_i}$ are TT cores, $i=1,\ldots,N$.

The ranks of the T3 decomposition are determined by the ranks of the matricization and the matrix unfolding of the tensor. For a tensor \(\mathcal{T}\in\mathbb{R}^{I_1\times I_2\times\cdots\times I_N}\), let \(\mu_i\) denote the target truncation rank of its \(i\)-th matricization \(\mathbf{T}_{(i)}\), corresponding to the Tucker rank, and let \(\tau_i\) denote the target truncation rank of its \(i\)-th matrix unfolding \(\mathbf{T}_{[i]}\), corresponding to the TT rank. That is, the Tucker rank vector is \(\boldsymbol{\mu}= (\mu_1,\mu_2,\cdots,\mu_N)\) and the TT rank vector is \(\boldsymbol{\tau} = (1,\tau_1,\cdots ,\tau_{N-1},1)\). The tensor \(\mathcal{T}\) admits a low-rank T3 decomposition if and only if both its matricizations and its matrix unfoldings are low-rank. 

The T3 decomposition representation can be obtained by the deterministic T3-SVD algorithm \ref{alg:det_t3}. The algorithm constructs the T3 representation by alternately performing Tucker decomposition and TT decomposition. During the execution of the algorithm, the \(i\)-th Tucker step operates on a local intermediate matrix \(\mathbf{A}_i \in \mathbb{R}^{I_i \times C_i^{\mathrm{Tucker}}}\) (with \(C_i^{\mathrm{Tucker}} = \tau_{i-1} \prod_{j>i} I_j\)), and the \(i\)-th TT step operates on a local intermediate matrix \(\mathbf{B}_i \in \mathbb{R}^{R_i^{\mathrm{TT}} \times C_i^{\mathrm{TT}}}\) with \(R_i^{\mathrm{TT}} = \tau_{i-1} \mu_i\) and \(C_i^{\mathrm{TT}} = \prod_{j>i} I_j\). 

\begin{algorithm}[htpb]
	\caption{Deterministic T3-SVD}
	\label{alg:det_t3}
	\begin{algorithmic}[1]
		\Require Tensor $\mathcal{T} \in \mathbb{R}^{I_1 \times I_2 \times \cdots \times I_N}$, Tucker ranks $\mathbf{\mu} = (\mu_1, \mu_2, \ldots, \mu_N)$, TT ranks $\mathbf{\tau} = (\tau_0,\tau_1, \tau_2, \ldots, \tau_{N-1},\tau_N)$
		\Ensure Tucker bases $\mathbf{U}_1, \mathbf{U}_2, \ldots, \mathbf{U}_N$, TT cores $\mathcal{G}_1, \mathcal{G}_2, \ldots, \mathcal{G}_N$
		
		\State Initialization: set $\tau_0 = 1$, $\mathbf{X} \leftarrow \mathcal{T}$, 
		
		\For{$i = 1$ \textbf{to} $N$}
		\State \textbf{Step A: Tucker decomposition (matricization)}
		\State Reshape $\mathbf{X}$ into a matrix $\mathbf{A}_i \in \mathbb{R}^{I_i \times (\tau_{\text{i-1}} \prod_{j>i} I_j)}$
		\State Compute SVD: $\mathbf{A}_i = \mathbf{U}_i \boldsymbol{\Sigma}_i^{\text{Tucker}} \mathbf{V}_i^T$
		\State Truncate to the target Tucker rank $\mu_i$:
		\State \quad $\mathbf{U}_i = \mathbf{U}_i(:, 1:\mu_i)$, $\boldsymbol{\Sigma}_i^{\text{Tucker}} = \boldsymbol{\Sigma}_i^{\text{Tucker}}(1:\mu_i, 1:\mu_i)$, $\mathbf{V}_i = \mathbf{V}_i(:, 1:\mu_i)$
		\State Update the residual tensor: $\mathbf{X} = \boldsymbol{\Sigma}_i^{\text{Tucker}} \mathbf{V}_i^T$
		
		\If{$i < N$}
		\State \textbf{Step B: TT decomposition (matrix unfolding)}
		\State Reshape $\mathbf{X}$ into a matrix $\mathbf{B}_i \in \mathbb{R}^{(\tau_{\text{i-1}} \mu_i) \times \prod_{j>i} I_j}$
		\State Compute SVD: $\mathbf{B}_i = \mathbf{W}_i \boldsymbol{\Sigma}_i^{\text{TT}} \mathbf{Z}_i^T$
		\State Truncate to the target TT rank $\tau_i$:
		\State \quad $\mathbf{W}_i = \mathbf{W}_i(:, 1:\tau_i)$, $\boldsymbol{\Sigma}_i^{\text{TT}} = \boldsymbol{\Sigma}_i^{\text{TT}}(1:\tau_i, 1:\tau_i)$, $\mathbf{Z}_i = \mathbf{Z}_i(:, 1:\tau_i)$
		\State Store the TT core: $\mathcal{G}_i = \operatorname{reshape}(\mathbf{W}_i, \tau_{i-1}, \mu_i, \tau_i)$
		\State Update the residual tensor: $\mathbf{X} = \boldsymbol{\Sigma}_i^{\text{TT}} \mathbf{Z}_i^T$
		\State $\mathbf{X} = \operatorname{reshape}(\mathbf{X}, \tau _i, I_{i+1}, \ldots, I_N)$
		\Else
		\State $\mathcal{G}_N = \operatorname{reshape}(\mathbf{X}^T, \tau_{N-1}, \mu_N, 1)$
		\EndIf
		\EndFor
	\end{algorithmic}
\end{algorithm}

\subsection{Theoretical Error Analysis}
To further investigate the approximation accuracy of the T3 decomposition, we first establish a theoretical error bound for the deterministic T3-SVD based on the truncation errors introduced by the Tucker and Tensor Train decompositions.

\begin{theorem}
	\label{thm:T3-SVD-frobenius-error-corrected}
	Let tensor $\mathcal T\in\mathbb R^{I_1\times I_2\times\cdots\times I_N}$, and the Tucker truncation ranks and TT truncation ranks be $\mathbf \mu=(\mu_1,\ldots,\mu_N)$ and $\mathbf \tau=(\tau_0,\tau_1,\ldots,\tau_{N-1},\tau_{N})$ respectively, where $\tau_0=\tau_N=1$. Applying truncated SVD in each Tucker and TT truncation step yields the approximate tensor. Then
	\[
	\widetilde{\mathcal T}
	=
	\mathcal G_1 \times_2^1\mathcal G_2 \times_3^1\cdots \times_3^1\mathcal G_N
	\times_1\mathbf U_1 \times_2\mathbf U_2 \cdots \times_N\mathbf U_N
	\]
	satisfies
	\begin{equation}
		\label{eq:T3-SVD-error-singular-values}
		\begin{aligned}
			\|\mathcal T-\widetilde{\mathcal T}\|_F
			\leq{}&
			\sum_{i=1}^{N}
			\left(
			\sum_{j>\mu_i}
			\sigma_j(\mathbf T_{(i)})^2
			\right)^{1/2}
			+
			\sum_{i=1}^{N-1}
			\left(
			\sum_{j>\tau_i}
			\sigma_j(\mathbf T_{[i]})^2
			\right)^{1/2},
		\end{aligned}
	\end{equation}
\end{theorem}

\begin{proof}
	Let
	\[
	\mathcal{T}'=\mathcal{K}\times_{1}\mathbf{U}_1\times_{2}\cdots\times_N\mathbf{U}_N,
	\qquad
	\widetilde{\mathcal{K}}=\mathcal{G}_1 \times_2^1 \mathcal{G}_2 \times_3^1 \cdots \times_{3}^1 \mathcal{G}_{N},
	\]
	so that $\widetilde{\mathcal T}=\widetilde{\mathcal K}\times_1\mathbf U_1\times_2\cdots\times_N\mathbf U_N$. By the triangle inequality,
	\begin{equation}\label{eq:tri}
		\|\mathcal{T}-\widetilde{\mathcal{T}}\|_F
		\le
		\|\mathcal{T}-\mathcal{T}'\|_F
		+
		\|\mathcal{T}'-\widetilde{\mathcal{T}}\|_F.
	\end{equation}
	The first term is the Tucker decomposition error. For the second term, since
	\[
	\mathcal{T}'-\widetilde{\mathcal{T}}
	=
	(\mathcal{K}-\widetilde{\mathcal{K}})\times_1\mathbf U_1\times_2\cdots\times_N\mathbf U_N
	\]
	and each $\mathbf U_j$ is column-orthogonal, the Kronecker product of the $\mathbf U_j$ is column-orthogonal and preserves the Frobenius norm, hence
	\begin{equation}\label{eq:second_term}
		\|\mathcal{T}'-\widetilde{\mathcal{T}}\|_F
		=
		\|\mathcal{K}-\widetilde{\mathcal{K}}\|_F.
	\end{equation}
	Substituting \eqref{eq:second_term} into \eqref{eq:tri} yields
	\begin{equation}\label{eq:decomp}
		\|\mathcal{T}-\widetilde{\mathcal{T}}\|_F
		\le
		\underbrace{\|\mathcal{T}-\mathcal{T}'\|_F}_{\text{Tucker error}}
		+
		\underbrace{\|\mathcal{K}-\widetilde{\mathcal{K}}\|_F}_{\text{TT error of the core tensor}}.
	\end{equation}
	
	By the standard Tucker truncation error bound and the TT-SVD truncation error bound \cite{Che2026,Che2020}, we have
	\begin{equation}\label{eq:tucker_bound}
		\|\mathcal{T}-\mathcal{T}'\|_F
		\le
		\sum_{i=1}^{N}
		\left(
		\sum_{j>\mu_i}
		\sigma_j(\mathbf T_{(i)})^2
		\right)^{1/2},
	\end{equation}
	and
	\begin{equation}\label{eq:tt_bound}
		\|\mathcal{K}-\widetilde{\mathcal{K}}\|_F
		\le
		\sum_{i=1}^{N-1}
		\left(
		\sum_{j>\tau_i}
		\sigma_j(\mathbf{K}_{[i]})^2
		\right)^{1/2},
	\end{equation}
	where $\mathbf T_{(i)}$ is the $i$-th matricization of the tensor and $\mathbf{K}_{[i]}$ is the $i$-th matrix unfolding of the core tensor.
	
	It remains to relate the singular values of $\mathbf{K}_{[i]}$ to those of the original tensor. By the unfolding--Kronecker relation, the $i$-th matrix unfolding $\mathbf{T}_{[i]}$ of $\mathcal{T}$ admits the factorization
	\begin{equation}\label{eq:unfold_factor}
		\mathbf{K}_{[i]}
		=
		(\mathbf{U}_1 \otimes \cdots \otimes \mathbf{U}_i)^T \,
		\mathbf{T}_{[i]} \,
		(\mathbf{U}_{i+1} \otimes \cdots \otimes \mathbf{U}_N)
		=
		\mathbf{P}^T \mathbf{T}_{[i]} \mathbf{Q},
	\end{equation}
	where
	\[
	\mathbf{P}=\mathbf{U}_1\otimes\cdots\otimes\mathbf{U}_i,
	\qquad
	\mathbf{Q}=\mathbf{U}_{i+1}\otimes\cdots\otimes\mathbf{U}_N.
	\]
	Since each $\mathbf{U}_j$ is column orthogonal, the Kronecker products preserve column orthogonality
	\[
	\mathbf{P}^T\mathbf{P}=\mathbf{I},
	\qquad
	\mathbf{Q}^T\mathbf{Q}=\mathbf{I}.
	\]
	Hence $\mathbf{P}$ and $\mathbf{Q}$ are isometries, so that $\|\mathbf{P}\|_2=\|\mathbf{Q}\|_2=1$.
	By the singular value inequality for matrix products,
	\[
	\sigma_j(\mathbf A\mathbf B)
	\leq
	\|\mathbf B\|_2\sigma_j(\mathbf A),
	\qquad
	\sigma_j(\mathbf B\mathbf A)
	\leq
	\|\mathbf B\|_2\sigma_j(\mathbf A).
	\]
	we obtain from \eqref{eq:unfold_factor} that
	\begin{equation}
		\label{eq:sigma_ineq}
		\begin{aligned}
			\sigma_j(\mathbf K_{[i]})
			=
			\sigma_j(\mathbf P_i^T
			\mathbf T_{[i]}\mathbf Q_i)
			\leq
			\|\mathbf P_i^T\|_2
			\|\mathbf Q_i\|_2
			\sigma_j(\mathbf T_{[i]})
			=
			\sigma_j(\mathbf T_{[i]}).
		\end{aligned}
	\end{equation}
	
	Inequality \eqref{eq:sigma_ineq} gives $\sigma_j(\mathbf{K}_{[i]})\le\sigma_j(\mathbf{T}_{[i]})$ for every $j$. Substituting this into \eqref{eq:tt_bound} yields
	\begin{equation}\label{eq:tt_bound_relaxed}
		\|\mathcal{K}-\widetilde{\mathcal{K}}\|_F
		\le
		\sum_{i=1}^{N-1}
		\left(
		\sum_{j>\tau_i}
		\sigma_j(\mathbf{T}_{[i]})^2
		\right)^{1/2}.
	\end{equation}
	Finally, combining \eqref{eq:tucker_bound} and \eqref{eq:tt_bound_relaxed} with \eqref{eq:decomp}, we obtain
	\begin{align*}
		\|\mathcal{T}-\widetilde{\mathcal{T}}\|_F
		\leq{}&
		\sum_{i=1}^{N}
		\left(
		\sum_{j>\mu_i}
		\sigma_j(\mathbf T_{(i)})^2
		\right)^{1/2}
		+
		\sum_{i=1}^{N-1}
		\left(
		\sum_{j>\tau_i}
		\sigma_j(\mathbf T_{[i]})^2
		\right)^{1/2},
	\end{align*}
	which completes the proof.
\end{proof}

\section{The Randomized T3-SVD}
\label{sec:The Randomized T3-rSVD Algorithm}
This section introduces the randomized T3-SVD (T3-rSVD) algorithm proposed in this paper. Built upon the deterministic T3-SVD algorithm, this algorithm retains the overall framework of alternating Tucker decomposition and TT decomposition, and only replaces the involved matrix truncated SVD with randomized SVD. Specifically, in each Tucker step and TT step of T3-SVD, the current tensor to be decomposed is first matricized accordingly, and then random projection is used to construct an approximate dominant singular subspace, from which the required low-rank factors are obtained. By avoiding full deterministic SVD on large-scale matrices, the proposed algorithm can reduce computational overhead while maintaining good approximation accuracy. The following first briefly introduces the randomized SVD adopted in this paper, and then presents the specific steps of randomized T3-SVD and its hybrid strategy.

\subsection{Randomized SVD}
Randomized SVD \cite{Halko2011,Che2020} is a typical class of randomized algorithms for computing low-rank matrix approximations, and serves as the fundamental subroutine of the randomized T3-SVD proposed in this paper. Given a matrix $\mathbf{A}\in\mathbb{R}^{m\times n}$ and a target rank $k$, the algorithm approximately captures the dominant singular subspace of $\mathbf{A}$ via random projection, and computes a low-rank approximation within this subspace. The specific computational procedure is detailed in Algorithm \ref{alg:rand_svd}.

\begin{algorithm}[htbp]
	\caption{Randomized SVD}
	\label{alg:rand_svd}
	\begin{algorithmic}[1]
		\Require Matrix $\mathbf{A} \in \mathbb{R}^{m \times n}$, target rank $k$, oversampling parameter $p$, power iteration count $q$, and sketch size $\ell=\min(k+p,\min(m,n))$
		\Ensure Approximate SVD: $\mathbf{A} \approx \mathbf{U} \boldsymbol{\Sigma} \mathbf{V}^T$
		
		\State Generate a random matrix $\boldsymbol{\Omega} \in \mathbb{R}^{n \times \ell}$ (standard Gaussian matrix)
		\State Compute $\mathbf{Y} = \mathbf{A} \boldsymbol{\Omega}$
		\For{$j = 1$ to $q$}
		\State $\mathbf{Y} = \mathbf{A}(\mathbf{A}^T \mathbf{Y})$ \Comment{Power iteration}
		\EndFor
		\State Compute the QR decomposition: $\mathbf{Y} = \mathbf{Q} \mathbf{R}$
		\State Compute $\mathbf{B} = \mathbf{Q}^T \mathbf{A} \in \mathbb{R}^{\ell \times n}$
		\State Perform standard SVD on $\mathbf{B}$: $\mathbf{B} = \widetilde{\mathbf{U}} \boldsymbol{\Sigma} \mathbf{V}^T$
		\State Recover left singular vectors: $\mathbf{U} = \mathbf{Q} \widetilde{\mathbf{U}}(:, 1:k)$
		\State Truncate singular values: $\boldsymbol{\Sigma} = \boldsymbol{\Sigma}(1:k, 1:k)$, $\mathbf{V} = \mathbf{V}(:, 1:k)$
	\end{algorithmic}
\end{algorithm}

For error bounds of randomized SVD, related theories in randomized numerical linear algebra can be found in \cite{Halko2011,Martinsson2020}. We first provide the local Frobenius norm error estimate corresponding to the randomized SVD implementation. Unlike the classical Gaussian range finder analysis, which is restricted to $q=0$, the following establishes the Frobenius norm error bound for any integer $q\geq 0$ by directly utilizing the random subspace generated by power iterations and its QR orthonormal basis.

For a matrix $\mathbf{A}\in\mathbb{R}^{m\times n}$, let the singular value decomposition of $\mathbf{A}$ be

\begin{equation}
	A = \underbrace{\mathbf{U}}_{m\times n}
	\overset{\begin{array}{cc}k & n-k\end{array}}{
		\begin{bmatrix}
			\boldsymbol{\Sigma}_1& \\
			& \boldsymbol{\Sigma}_2
		\end{bmatrix}
	}
	\overset{\begin{array}{c}n\end{array}}{
		\begin{bmatrix}
			\mathbf{V_1}^T \\
			\mathbf{V_2}^T
		\end{bmatrix}
	}
	\;\begin{array}{r}
		k \\
		n-k
	\end{array}
	\label{eq:9.1}
\end{equation}
where $\boldsymbol{\Sigma}_1$ contains the first $k$ singular values. We assume that \(\boldsymbol{\Omega}\in\mathbb{R}^{n\times \ell}\) is a standard Gaussian random matrix, meaning \(\boldsymbol{\Omega}=(\omega_{ij})\) with \(\omega_{ij}\sim \mathcal{N}(0,1)\) independent across all \(i,j\), sketch size $\ell=\min(k+p,\min(m,n))$ and we define $\boldsymbol{\Omega}_1=\mathbf{V}_1^T\boldsymbol{\Omega}$ and $\boldsymbol{\Omega}_2=\mathbf{V}_2^T\boldsymbol{\Omega}$.

For the power iteration count $q\geq0$, we define $\mathbf{Y}=(\mathbf{A}\mathbf{A}^T)^q\mathbf{A}\boldsymbol{\Omega}$.
\label{eq:power_sample_matrix}
It follows from the singular value decomposition that

\begin{equation}
	\mathbf{Y} = \underbrace{\mathbf{U}}_{m\times n}
	\overset{\ell}{
		\begin{bmatrix}
		\boldsymbol{\Sigma}_1^{2q+1}
		\boldsymbol{\Omega}_1\\
		\boldsymbol{\Sigma}_2^{2q+1}
		\boldsymbol{\Omega}_2
		\end{bmatrix}
	}
	\;\begin{array}{r}
		k \\
		n-k
	\end{array}
	\label{eq:4.2}
\end{equation}

Perform QR decomposition on $\mathbf{Y}$: $\mathbf{Y}=\mathbf{Q}\mathbf{R}$, where the columns of $\mathbf{Q}$ constitute an orthonormal basis for $\operatorname{range}(\mathbf{Y})$. Hence, $\operatorname{range}(\mathbf{Q}) = \operatorname{range}(\mathbf{Y})$, and the orthogonal projector is $\mathbf{P}_{\mathbf{Y}} = \mathbf{Q}\mathbf{Q}^T$.

\begin{theorem}
	\label{theorem:power_range_frob}
	Under the notation and assumptions introduced above, let $q\geq 0$,
	and let $\mathbf Q$ be an orthonormal basis for
	$\operatorname{range}(\mathbf Y)$, $
	Q\in\mathbb R^{m\times \ell}$, that is,
	\[
	\operatorname{range}(\mathbf Q)
	=
	\operatorname{range}(\mathbf Y),
	\qquad
	\mathbf Q^T\mathbf Q=\mathbf{I}_\ell.
	\]
	
	If $\sigma_k(\mathbf A)>0$ and
	$\boldsymbol\Omega_1$ has full row rank, then
	\begin{equation}
		\left\|
		(\mathbf I-\mathbf Q\mathbf Q^T)\mathbf A
		\right\|_F^2
		\leq
		\left\|\boldsymbol\Sigma_2\right\|_F^2
		+
		\left\|
		\boldsymbol\Sigma_2^{2q+1}
		\boldsymbol\Omega_2
		\boldsymbol\Omega_1^\dagger
		\boldsymbol\Sigma_1^{-2q}
		\right\|_F^2.
		\label{eq:power_range_determination}
	\end{equation}
	
	This is a deterministic error bound for any test matrix
	$\boldsymbol\Omega$ such that $\boldsymbol\Omega_1$ has full row rank.
	In particular, when $\boldsymbol\Omega$ is a standard Gaussian random matrix, $\boldsymbol\Omega_1$ has full row rank with probability one.
\end{theorem}

\begin{theorem}\label{theorem:final_power_rsvd_frob}
Let \(\mathbf{A}\in\mathbb{R}^{m\times n}\), \(r=\min(m,n)\), and \(1\le k<r\). In the practical randomized SVD, after the QR decomposition, we construct $\mathbf{B} = \mathbf{Q}^T\mathbf{A}\in \mathbb{R}^{n\times\ell}$, where
\(k\le\ell\le\min(m,n)\), and let $\mathbf{B}_k$ be the best rank-$k$ truncated SVD of $\mathbf{B}$. The final output is $\widetilde{\mathbf{A}}_k := \mathbf{Q}\mathbf{B}_k$. Under the assumptions of \cref{theorem:power_range_frob}, the reconstructed approximation satisfies
\begin{equation}
\|\mathbf{A}-\widetilde{\mathbf{A}}_k\|_F^2
\leq2\|\boldsymbol{\Sigma}_2\|_F^2
+\left\|\boldsymbol{\Sigma}_2^{2q+1}\boldsymbol{\Omega}_2\boldsymbol{\Omega}_1^{\dagger}\boldsymbol{\Sigma}_1^{-2q}\right\|_F^2.
\label{eq:power_range_det}
\end{equation}
\end{theorem}

The proofs of \cref{theorem:power_range_frob} and \cref{theorem:final_power_rsvd_frob} are analogous to those in \cite{Halko2011}; detailed proofs are provided in the appendix \cref{app:rsvd_bounds}.

\begin{theorem}
\label{thm:rsvd_high_prob_frob}
 Let the truncation error be
 $\Delta_k(\mathbf A)=\|\boldsymbol{\Sigma}_2\|_F$ and spectral-gap ratio $
 \rho_k=\frac{\sigma_{k+1}(\mathbf A)}{\sigma_k(\mathbf A)}$. For any parameters \(t \ge 1\) and \(u \ge 1\), in the practical randomized SVD with power iteration count \(q \ge 0\), the Frobenius error of the final output \(\widetilde{\mathbf{A}}_k\) satisfies
\begin{equation}
\|\mathbf{A}-\widetilde{\mathbf{A}}_k\|_F^2
\leq
\left(
2 +
\left( \frac{e\sqrt{k+p}}{p+1} \cdot t \cdot (\sqrt{n-k} + \sqrt{k+p} + u) \right)^2\rho_k^{4q}
\right)
\Delta_k(\mathbf{A})^2
\label{eq:high_prob_rsvd_bound}
\end{equation}
with probability at least $1 - t^{-(p+1)} - e^{-u^2/2}$.
\end{theorem}

\begin{proof}
First, by Theorem \ref{theorem:final_power_rsvd_frob}, for any given random matrix \(\boldsymbol{\Omega}\), we have
\begin{equation}
\|\mathbf{A}-\widetilde{\mathbf{A}}_k\|_F^2
\leq
2\|\boldsymbol{\Sigma}_2\|_F^2
+
\left\|\boldsymbol{\Sigma}_2^{2q+1}\boldsymbol{\Omega}_2\boldsymbol{\Omega}_1^{\dagger}\boldsymbol{\Sigma}_1^{-2q}\right\|_F^2.
\label{eq:step1}
\end{equation}

Next, we bound the random term in \eqref{eq:step1}. Utilizing the submultiplicativity of the matrix Frobenius norm \(\|XYZ\|_F \le \|X\|_2 \|Y\|_F \|Z\|_2\) to split \(\boldsymbol{\Sigma}_2^{2q+1}\), we obtain
\begin{equation}
\left\|\boldsymbol{\Sigma}_2^{2q+1}\boldsymbol{\Omega}_2\boldsymbol{\Omega}_1^{\dagger}\boldsymbol{\Sigma}_1^{-2q}\right\|_F
\leq
\|\boldsymbol{\Sigma}_2^{2q}\|_2 \cdot \|\boldsymbol{\Sigma}_2\boldsymbol{\Omega}_2\boldsymbol{\Omega}_1^{\dagger}\|_F \cdot \|\boldsymbol{\Sigma}_1^{-2q}\|_2.
\end{equation}
Let the local spectral gap ratio be $\rho_k = \sigma_{k+1}(\mathbf{A}) / \sigma_k(\mathbf{A})$. Since \(\boldsymbol{\Sigma}_1\) and \(\boldsymbol{\Sigma}_2\) are diagonal matrices, their spectral norms equal the corresponding largest singular values, i.e., \(\|\boldsymbol{\Sigma}_2^{2q}\|_2 = \sigma_{k+1}^{2q}\) and \(\|\boldsymbol{\Sigma}_1^{-2q}\|_2 = \sigma_k^{-2q}\). Therefore,
\begin{equation}
\left\|\boldsymbol{\Sigma}_2^{2q+1}\boldsymbol{\Omega}_2\boldsymbol{\Omega}_1^{\dagger}\boldsymbol{\Sigma}_1^{-2q}\right\|_F^2
\leq
\rho_k^{4q} \cdot \|\boldsymbol{\Sigma}_2\boldsymbol{\Omega}_2\boldsymbol{\Omega}_1^{\dagger}\|_F^2
\leq
\rho_k^{4q} \cdot \|\boldsymbol{\Sigma}_2\|_F^2 \cdot \|\boldsymbol{\Omega}_2\boldsymbol{\Omega}_1^{\dagger}\|_2^2.
\label{eq:step2}
\end{equation}

Since \(\boldsymbol{\Omega}_1\) and \(\boldsymbol{\Omega}_2\) are independent, we control them separately using Gaussian concentration inequalities.

According to Proposition 10.4 in \cite{Halko2011} (spectral norm bound for pseudo-inverse matrices), for any \(t \ge 1\),
\begin{equation}
\mathbb{P}\left\{ \|\boldsymbol{\Omega}_1^{\dagger}\|_2 \ge \frac{e\sqrt{k+p}}{p+1} \cdot t \right\} \le t^{-(p+1)}.
\end{equation}
We define the event \(E_1 = \left\{ \|\boldsymbol{\Omega}_1^{\dagger}\|_2 \le \frac{e\sqrt{k+p}}{p+1} t \right\}\), then the probability of the complement event is \(\mathbb{P}(E_1^c) \le t^{-(p+1)}\).

Since \(\boldsymbol{\Omega}_2\) is an \((n-k) \times (k+p)\) Gaussian matrix, according to Proposition 10.3 in \cite{Halko2011}, its expectation is bounded by \(\sqrt{n-k} + \sqrt{k+p}\), and its Lipschitz constant is 1. Thus, for any \(u \ge 1\),
\begin{equation}
\mathbb{P}\left\{ \|\boldsymbol{\Omega}_2\|_2 \ge \sqrt{n-k} + \sqrt{k+p} + u \right\} \le e^{-u^2/2}.
\end{equation}
We define the event \(E_2 = \left\{ \|\boldsymbol{\Omega}_2\|_2 \le \sqrt{n-k} + \sqrt{k+p} + u \right\}\), then the probability of the complement event is \(\mathbb{P}(E_2^c) \le e^{-u^2/2}\).

By \(\|\boldsymbol{\Omega}_2\boldsymbol{\Omega}_1^{\dagger}\|_2 \le \|\boldsymbol{\Omega}_2\|_2 \|\boldsymbol{\Omega}_1^{\dagger}\|_2\), when both events \(E_1\) and \(E_2\) occur simultaneously, we have
\begin{equation}
\|\boldsymbol{\Omega}_2\boldsymbol{\Omega}_1^{\dagger}\|_2^2
\leq
\left( \frac{e\sqrt{k+p}}{p+1} \cdot t \cdot (\sqrt{n-k} + \sqrt{k+p} + u) \right)^2.
\label{eq:step3}
\end{equation}

Substituting \eqref{eq:step3} into \eqref{eq:step2}, and then back into \eqref{eq:step1}, utilizing \(\|\boldsymbol{\Sigma}_2\|_F^2 = \Delta_k(\mathbf{A})^2\), we prove that \eqref{eq:high_prob_rsvd_bound} holds under the event \(E_1 \cap E_2\).

The probability that the inequality holds is
\begin{equation}
\mathbb{P}(E_1 \cap E_2)
=
1 - \mathbb{P}(E_1^c \cup E_2^c)
\ge
1 - \mathbb{P}(E_1^c) - \mathbb{P}(E_2^c)
\ge
1 - t^{-(p+1)} - e^{-u^2/2}.
\end{equation}
This completes the proof.
\end{proof}

\begin{corollary}
	For any prescribed failure probability $\delta\in(0,1)$, we choose
	\[
	t=\left(\frac{2}{\delta}\right)^{1/(p+1)},
	\qquad
	u=\sqrt{2\log\left(\frac{2}{\delta}\right)}.
	\]
	Then, with probability at least $1-\delta$,
\begin{equation*}
	\begin{aligned}
		&\|\mathbf{A}-\widetilde{\mathbf{A}}_k\|_F^2\\
		&\leq
		\Biggl[
		2
		+
		\Biggl(
		\frac{e\sqrt{k+p}}{p+1}
		\Bigl(\frac{2}{\delta}\Bigr)^{1/(p+1)}
		\Bigl(
		\sqrt{n-k}+\sqrt{k+p}
		+\sqrt{2\log\bigl(2/\delta\bigr)}
		\Bigr)
		\Biggr)^{\!2}
		\rho_k^{4q}
		\Biggr]\Delta_k(\mathbf{A})^2 .
	\end{aligned}
\end{equation*}
\end{corollary}

\begin{corollary}
	\label{cor:rsvd_high_prob_frob_no_gap}
	Under the notation and assumptions of Theorem~\ref{thm:rsvd_high_prob_frob}, since the singular values are ordered, $\rho_k\le 1$, hence
	$\rho_k^{4q}\le 1$ for all $q\ge 0$. Therefore, for any parameters
	$t\ge 1$ and $u\ge 1$, the Frobenius error of the practical randomized SVD
	output $\widetilde{\mathbf{A}}_k$ satisfies
	\begin{equation}
		\|\mathbf{A}-\widetilde{\mathbf{A}}_k\|_F^2
		\leq
		\left(
		2+
		\left(
		\frac{e\sqrt{k+p}}{p+1}\cdot t\cdot
		\big(\sqrt{n-k}+\sqrt{k+p}+u\big)
		\right)^2
		\right)
		\Delta_k(\mathbf{A})^2
		\label{eq:high_prob_rsvd_bound_no_gap}
	\end{equation}
	with probability at least $1-t^{-(p+1)}-e^{-u^2/2}$.
\end{corollary}

To avoid the explicit dimension-dependent factor in
\eqref{eq:high_prob_rsvd_bound}, Appendix~\ref{app:dimension_free_bounds}
provides an expected squared Frobenius error bound and a corresponding
probability bound, both retaining the spectral-gap factor
\(\rho_k^{4q}\).

\subsection{T3-rSVD Algorithm and Error Analysis}
\label{sec:theoretical_analysis}

The proposed T3-rSVD algorithm \ref{alg:rand_t3} differs from applying randomized Tucker and randomized TT decompositions independently. In the T3 framework, the randomized Tucker stage first computes the mode-wise factor matrices and produces a reduced core; the randomized TT stage is then applied to this reduced core rather than to the original tensor. Hence the dimensions and unfoldings in the second stage depend on the subspaces obtained in the first. This sequential dependence matters for both implementation and error analysis, since the Tucker-stage approximation affects the size and numerical properties of the core processed by the TT stage. The algorithm therefore uses a common randomized SVD procedure in both stages while preserving the order and structure of the original T3-SVD.

Moreover, the hybrid strategy with deterministic fallback is applied at the level of individual matrix factorizations. For each local matrix, the effective sketch size and target rank are compared with the matrix dimensions; if randomization is not expected to reduce cost, the factorization is performed by deterministic truncated SVD. This local decision retains randomized acceleration for sufficiently large, low-rank matrices while avoiding unnecessary randomization for small or nearly full-rank matrices.

\begin{algorithm}[htbp]
	\caption{Randomized T3-rSVD}
	\label{alg:rand_t3}
	\begin{algorithmic}[1]
		\Require Tensor $\mathcal{T} \in \mathbb{R}^{I_1 \times \cdots \times I_N}$, Tucker ranks $\mathbf{\mu} = (\mu_1, \mu_2, \ldots, \mu_N)$, TT ranks $\mathbf{\tau} = (\tau_0,\tau_1, \tau_2, \ldots, \tau_{N-1},\tau_N)$, oversampling parameter $p$, power iteration count $q$
		\Ensure Tucker bases $\mathbf{U}_1, \ldots, \mathbf{U}_N$, TT cores $\mathcal{G}_1, \ldots, \mathcal{G}_N$
		
		\State Initialization: set $\tau_0 = 1$, $\mathbf{X} \leftarrow \mathcal{T}$
		
		\For {$i = 1$ to $N$}
		\State \textbf{Step A: Tucker decomposition (randomized SVD)}
		\State Reshape $\mathbf{X}$ into a matrix $\mathbf{A}_i \in \mathbb{R}^{I_i \times (\tau_{i-1} \prod_{j>i} I_j)}$
		\State Call Algorithm \ref{alg:rand_svd}: $[\mathbf{U}_i, \boldsymbol{\Sigma}_i^{\text{Tucker}}, \mathbf{V}_i] = \text{rSVD}(\mathbf{A}_i, \mu_i, p, q)$
		\State Update the residual tensor: $\mathbf{X} = \boldsymbol{\Sigma}_i^{\text{Tucker}} \mathbf{V}_i^T$  
		
		\If{$i < N$}
		\State \textbf{Step B: TT decomposition (randomized SVD)}
		\State Reshape $\mathbf{X}$ into a matrix $\mathbf{B}_i \in \mathbb{R}^{(\tau_{i-1} \mu_i) \times \prod_{j>i} I_j}$
		\State Call Algorithm \ref{alg:rand_svd}: $[\mathbf{W}_i, \boldsymbol{\Sigma}_i^{\text{TT}}, \mathbf{Z}_i] = \text{rSVD}(\mathbf{B}_i, \tau_i, p, q)$
		\State Store the TT core: $\mathcal{G}_i = \text{reshape}(\mathbf{W}_i, \tau_{i-1}, \mu_i, \tau_i)$
		\State Update the residual tensor: $\mathbf{X} = \boldsymbol{\Sigma}_i^{\text{TT}} \mathbf{Z}_i^T$
		\Else
		\State $\mathcal{G}_N = \text{reshape}(\mathbf{X}^T, \tau_{N-1}, \mu_N, 1)$
		\EndIf
		\EndFor
	\end{algorithmic}
\end{algorithm}

As in the deterministic T3-SVD, the Frobenius error of T3-rSVD is decomposed via the triangle inequality into a Tucker part and a TT part of the core tensor, but each truncation is now performed by a randomized SVD.

\begin{theorem}
	\label{thm:t3_rsvd_frob_highprob_no_gap}
	Let the oversampling parameter \(p\ge 2\) and the power iteration count \(q\ge 0\). We assume that \(\mathbf{T}_{(i)}\) is the \(i\)-th matricization of the original tensor \(\mathcal{T}\) and \(\mathbf{T}_{[i]}\) is its \(i\)-th matrix unfolding. We define
	\[
	\beta_i = \Big(\sum_{j>\mu_i}\sigma_j(\mathbf{T}_{(i)})^2\Big)^{1/2},
	\qquad
	\gamma_i = \Big(\sum_{j>\tau_i}\sigma_j(\mathbf{T}_{[i]})^2\Big)^{1/2}.
	\]
	We assume that all relevant singular values are positive. Let $t_i^{\mathrm{Tucker}}, u_i^{\mathrm{Tucker}}\ge 1$ for $i=1,\dots,N$ and $t_i^{\mathrm{TT}}, u_i^{\mathrm{TT}}\ge 1$ for $i=1,\dots,N-1$ be arbitrary step-dependent parameters.
	
	Then the output \(\widetilde{\mathcal{T}}\) of T3-rSVD satisfies
	\[
	\|\mathcal{T} - \widetilde{\mathcal{T}}\|_F
	\le
	\sum_{i=1}^{N} \mathcal{B}_{\mu_i}^{\mathrm{Tucker}}(t_i^{\mathrm{Tucker}},u_i^{\mathrm{Tucker}})
	+
	\sum_{i=1}^{N-1} \mathcal{B}_{\tau_i}^{\mathrm{TT}}(t_i^{\mathrm{TT}},u_i^{\mathrm{TT}}),
	\]
	with probability at least
	\[
	1
	-
	\sum_{i=1}^{N}\Big((t_i^{\mathrm{Tucker}})^{-(p+1)}+e^{-(u_i^{\mathrm{Tucker}})^2/2}\Big)
	-
	\sum_{i=1}^{N-1}\Big((t_i^{\mathrm{TT}})^{-(p+1)}+e^{-(u_i^{\mathrm{TT}})^2/2}\Big),
	\]
	where the spectral-gap-free single-step bounds are
\begin{align*}
	&\mathcal{B}_{\mu_i}^{\mathrm{Tucker}}(t_i^{\mathrm{Tucker}},u_i^{\mathrm{Tucker}})
	=\\
	&\left(
	2
	+
	\left(
	\frac{e\sqrt{\mu_i+p}}{p+1}
	\cdot t_i^{\mathrm{Tucker}}
	\cdot
	\Big(
	\sqrt{\prod_{j\neq i} I_j - \mu_i} 
	+
	\sqrt{\mu_i+p}
	+
	u_i^{\mathrm{Tucker}}
	\Big)
	\right)^2
	\right)^{1/2}
	\beta_i,
	\\
	&\mathcal{B}_{\tau_i}^{\mathrm{TT}}(t_i^{\mathrm{TT}},u_i^{\mathrm{TT}})
	=\\
	&\left(
	2
	+
	\left(
	\frac{e\sqrt{\tau_i+p}}{p+1}
	\cdot t_i^{\mathrm{TT}}
	\cdot
	\Big(
	\sqrt{\prod_{j>i} \mu_j - \tau_i}   
	+
	\sqrt{\tau_i+p}
	+
	u_i^{\mathrm{TT}}
	\Big)
	\right)^2
	\right)^{1/2}
	\gamma_i.
\end{align*}
\(\prod_{j\neq i} I_j\) is the number of columns of the \(i\)-th matricization \(\mathbf{T}_{(i)}\) of tensor \(\mathcal{T}\), and \(\prod_{j> i} \mu_j\) is the number of columns of the matrix unfolding \(\mathbf{K}_{[i]}\) of the core tensor \(\mathcal{K}\).
\end{theorem}

\begin{proof}
	By the triangle inequality and the same decomposition as in the deterministic T3-SVD analysis, the total Frobenius error splits into the Tucker part and the TT part:
	\[
	\|\mathcal{T}-\widetilde{\mathcal{T}}\|_F
	\le
	\underbrace{\|\mathcal{T}-\mathcal{T}'\|_F}_{\text{Tucker part}}
	+
	\underbrace{\|\mathcal{K}-\widetilde{\mathcal{K}}\|_F}_{\text{TT part}}.
	\]
	From the deterministic analysis, the Tucker part is bounded by the sum of the errors at the $N$ Tucker steps, and the TT part by the sum of errors at the $N-1$ TT steps:
	\[
	\|\mathcal{T}-\mathcal{T}'\|_F
	\le
	\sum_{i=1}^{N}\|\mathbf{T}_{(i)}-\widetilde{\mathbf{T}}_{(i)}\|_F,
	\qquad
	\|\mathcal{K}-\widetilde{\mathcal{K}}\|_F
	\le
	\sum_{i=1}^{N-1}\|\mathbf{K}_{[i]}-\widetilde{\mathbf{K}}_{[i]}\|_F.
	\]
	At the \(i\)-th Tucker step, applying Corollary~\ref{cor:rsvd_high_prob_frob_no_gap} to \(\mathbf{T}_{(i)}\) with parameters \((t_i^{\mathrm{Tucker}},u_i^{\mathrm{Tucker}})\) yields
	\[
	\|\mathbf{T}_{(i)}-\widetilde{\mathbf{T}}_{(i)}\|_F
	\le
	\mathcal{B}_{\mu_i}^{\mathrm{Tucker}}(t_i^{\mathrm{Tucker}},u_i^{\mathrm{Tucker}})
	\]
	with failure probability at most \((t_i^{\mathrm{Tucker}})^{-(p+1)}+e^{-(u_i^{\mathrm{Tucker}})^2/2}\). Likewise, at the \(i\)-th TT step, applying the same bound to \(\mathbf{K}_{[i]}\) with parameters \((t_i^{\mathrm{TT}},u_i^{\mathrm{TT}})\) yields an error bound in terms of the singular values of \(\mathbf{K}_{[i]}\). Combining this with the theoretical analysis of the deterministic T3-SVD, specifically the inequality \(\sigma_j(\mathbf{K}_{[i]}) \le \sigma_j(\mathbf{T}_{[i]})\), we obtain
	\[
	\|\mathbf{K}_{[i]}-\widetilde{\mathbf{K}}_{[i]}\|_F
	\le
	\mathcal{B}_{\tau_i}^{\mathrm{TT}}(t_i^{\mathrm{TT}},u_i^{\mathrm{TT}})
	\]
	with failure probability at most \((t_i^{\mathrm{TT}})^{-(p+1)}+e^{-(u_i^{\mathrm{TT}})^2/2}\). 
	Summing the $N$ Tucker bounds and the $N-1$ TT bounds via the triangle inequality, and taking a union bound over the \(2N-1\) randomized SVD calls with their respective failure probabilities, gives the claimed inequality with probability at least
	\[
	1
	-
	\sum_{i=1}^{N}\Big((t_i^{\mathrm{Tucker}})^{-(p+1)}+e^{-(u_i^{\mathrm{Tucker}})^2/2}\Big)
	-
	\sum_{i=1}^{N-1}\Big((t_i^{\mathrm{TT}})^{-(p+1)}+e^{-(u_i^{\mathrm{TT}})^2/2}\Big).
	\]
\end{proof}

\begin{remark}
	The parameters $t_i^{\mathrm{Tucker}},u_i^{\mathrm{Tucker}}$ and $t_i^{\mathrm{TT}},u_i^{\mathrm{TT}}$ may be chosen differently at each step. This is useful in practice, for steps whose matrices have a favorable aspect ratio or a rapid singular-value decay, one may choose smaller $t_i,u_i$, which yields sharper bounds at the price of a slightly larger failure probability; while for ill-conditioned steps one may choose larger values, which yields looser bounds but a smaller failure probability. By the union bound, the total failure probability is simply the sum of the per-step failure probabilities,
	\[
	\sum_{i=1}^{N}\Big((t_i^{\mathrm{Tucker}})^{-(p+1)}+e^{-(u_i^{\mathrm{Tucker}})^2/2}\Big)
	+
	\sum_{i=1}^{N-1}\Big((t_i^{\mathrm{TT}})^{-(p+1)}+e^{-(u_i^{\mathrm{TT}})^2/2}\Big).
	\]
	When all steps use a common pair $(t,u)$, i.e., $t_i^{\mathrm{Tucker}}=t_i^{\mathrm{TT}}=t$ and $u_i^{\mathrm{Tucker}}=u_i^{\mathrm{TT}}=u$ for all $i$, the above theorem reduces to the uniform-parameter version with failure probability at most $(2N-1)(t^{-(p+1)}+e^{-u^2/2})$.
\end{remark}

We analyze T3-rSVD from two complementary perspectives. In the main text, we establish global error bounds for the randomized range construction and the resulting low-rank approximation, stated in terms of the singular-value tail, the oversampling parameter $p$, and the power iteration count $q$. In the appendix, we analyze the local matrices arising in the alternating Tucker--TT procedure. Because these matrices depend on the current ranks and intermediate unfolding, the appendix~\ref{app:local_matrix_error} treats their randomized SVD errors separately and does not claim a global bound for the full sequential algorithm. This keeps the main guarantees self-contained while documenting the local behavior that motivates the hybrid fallback.

\subsection{Hybrid Strategy with Deterministic Fallback}
\label{subsec:hybrid_fallback}

Randomized SVD may lose its advantage when the sketch size approaches the smaller matrix dimension, the target rank is large, or the matrix is small. We therefore introduce a hybrid strategy with deterministic fallback that switches between randomized and deterministic truncated SVD for each intermediate matrix.

For a matrix \(\mathbf{X}\in\mathbb{R}^{m\times n}\) with target rank \(k\), we let \(r=\min(m,n)\), and sketch size \(\ell=\min(k+p,r)\), the algorithm falls back to deterministic truncated SVD if any of the following holds:
\begin{enumerate}
	\item Sketch-size criterion: $\ell\geq\alpha r$, with $\alpha\in(0,1]$;
	\item Minimum matrix-size criterion: $r\leq m_0$, with $m_0>0$;
	\item Target-rank criterion: $k\geq\beta r$, with $\beta\in(0,1]$.
\end{enumerate}
Otherwise randomized SVD is used. We call this the \textit{hybrid mode}; applying randomized SVD at every step is the \textit{forced mode}.

The fallback preserves local accuracy. By the Eckart--Young--Mirsky theorem, deterministic truncated SVD gives the Frobenius-optimal rank-\(k\) approximation:
\[
\|\mathbf{X}-\mathbf{X}_k\|_F
=
\left(\sum_{j=k+1}^{r}\sigma_j^2(\mathbf{X})\right)^{1/2}
\leq
\|\mathbf{X}-\widetilde{\mathbf{X}}_k\|_F,
\]
where \(\mathbf{X}_k\) is deterministic and \(\widetilde{\mathbf{X}}_k\) is any rank-at-most-\(k\) randomized approximation. Thus replacing a randomized step by deterministic SVD cannot increase the local Frobenius error. This is only a \emph{local} property, however. it does not imply a smaller final tensor error in the sequential T3 algorithm, since later intermediate tensors depend on earlier factorizations. A global guarantee remains open and would require analyzing residual updates and orthogonality across the full procedure.

The complexity analysis in \cref{sec:complexity} motivates these criteria. Randomized SVD costs \(C_{\mathrm{rSVD}}=O((2q+2)mn\ell+(q+1)m\ell^2+n\ell^2)\),
whereas deterministic SVD costs \(C_{\mathrm{det}}=O(mnr)\). When \(\ell\ll r\), randomization reduces the leading cost; when \(\ell\) approaches \(r\), projection and QR overhead offset this gain. The three criteria target limited dimensional reduction, small-matrix overhead, and large relative target ranks, respectively. The first and third are related via \(\ell=\min(k+p,r)\) but measure different quantities. The thresholds \(\alpha, m_0, \beta\) are implementation-dependent practical parameters, not universal constants; asymptotic estimates motivate the fallback but do not guarantee runtime reduction for every matrix.

\begin{figure}[htbp]
	\centering
	\includegraphics[width=0.98\textwidth]
	{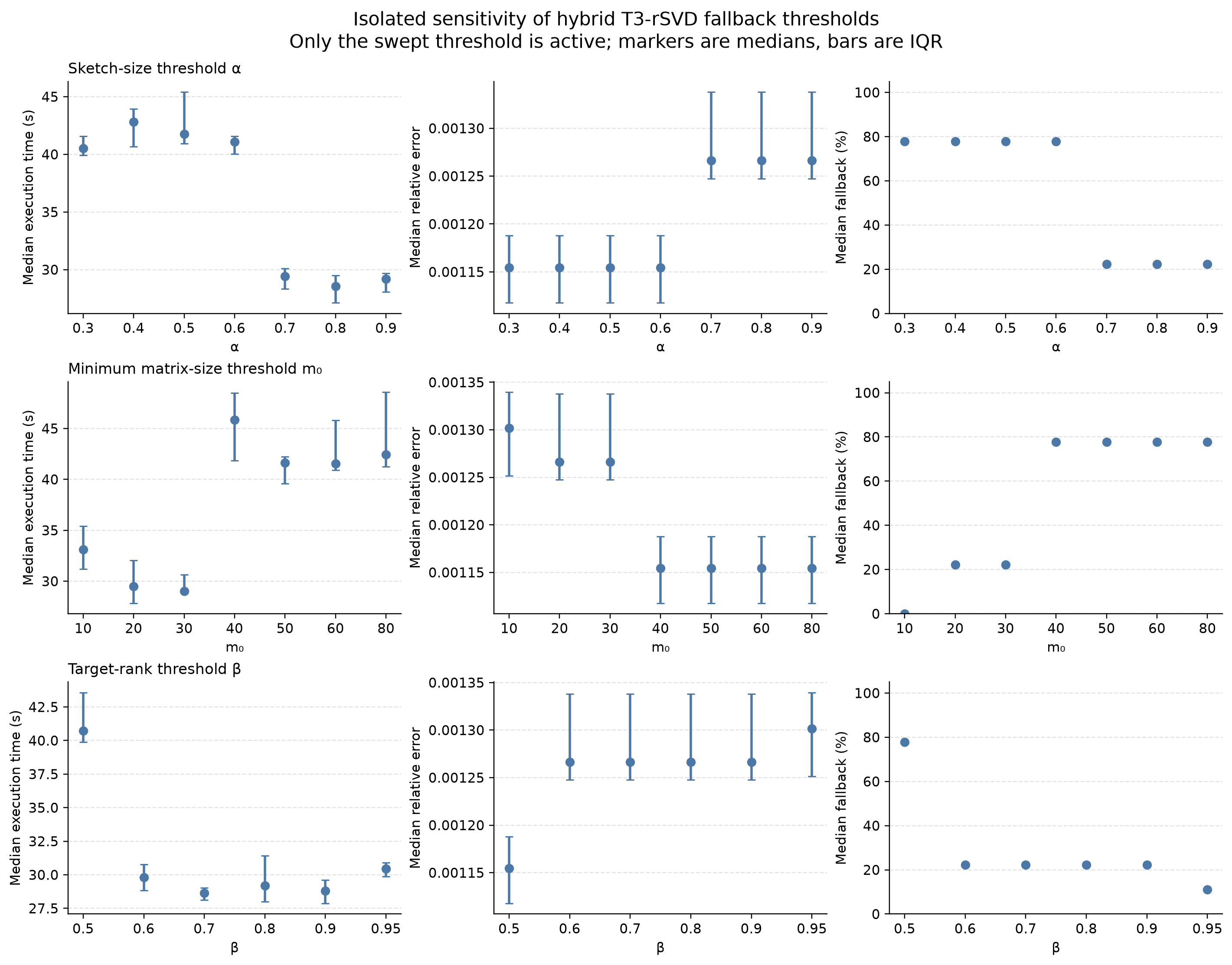}
	\caption{Sensitivity of the hybrid T3-rSVD fallback thresholds. Rows: sketch-size threshold \(\alpha\), minimum matrix-size threshold \(m_0\), target-rank threshold \(\beta\). Columns: execution time, relative Frobenius error, deterministic fallback frequency. Markers are medians over 10 repetitions; error bars are interquartile ranges. Only the threshold under investigation is active in each sweep.}
	\label{fig:hybrid_threshold_sensitivity}
\end{figure}

We evaluate the thresholds on the fifth-order random tensor of size \(I\times I\times I\times I\times J\), with \(I=40\), \(J=33\), from Example \ref{ex:sym_tensor} in \cref{sec:Numerical Experiments}, using Tucker ranks \((20,20,20,20,20)\) and TT ranks \((18,18,18,18)\). Each configuration is repeated 10 times. To isolate each criterion, we vary one threshold while disabling the other two, testing \(\alpha\in\{0.3,\ldots,0.9\}\), \(m_0\in\{10,20,30,40,50,60,80\}\), and \(\beta\in\{0.5,0.6,0.7,0.8,0.9,0.95\}\). We record execution time, relative Frobenius error, and deterministic fallback frequency. Figure~\ref{fig:hybrid_threshold_sensitivity} summarizes the results by medians and interquartile ranges.

The sensitivity results show that each threshold affects the balance among execution time, approximation error, and fallback frequency. For \(\alpha\), lower values cause more deterministic fallbacks and longer runtimes, while larger values reduce fallback frequency and generally shorten runtime; the median relative error rises slightly in the lower-fallback regime. For \(m_0\), small values trigger few or no fallbacks, whereas larger values cause more local decompositions to use deterministic truncated SVD. Intermediate values give a more favorable balance between runtime and fallback frequency; increasing \(m_0\) further does not improve runtime. For \(\beta\), intermediate values yield fewer fallbacks and shorter runtimes than the most restrictive setting. Raising \(\beta\) to its largest tested value reduces fallback frequency further but does not reduce runtime or relative error. Thus fewer fallbacks do not necessarily imply better overall performance.

Overall, the isolated sweeps suggest moderate-to-high \(\alpha\), intermediate \(m_0\), and intermediate-to-high \(\beta\) as reasonable candidates when shorter runtime with moderate fallback frequency is desired. These observations apply to the tested tensor and implementation.

\subsection{Algorithm Complexity Analysis}
\label{sec:complexity}

We analyze the computational cost of the T3 algorithms based on the actual local matrices processed at each step. At the \(i\)-th Tucker step, the local matrix is
\[
\mathbf{A}_i \in \mathbb{R}^{I_i \times C_i^{\mathrm{Tucker}}},\qquad
C_i^{\mathrm{Tucker}}=\tau_{i-1}\prod_{j>i}I_j,
\]
and at the subsequent \(i\)-th TT step,
\[
\mathbf{B}_i \in \mathbb{R}^{R_i^{\mathrm{TT}} \times C_i^{\mathrm{TT}}},\qquad
R_i^{\mathrm{TT}}=\tau_{i-1}\mu_i,\qquad
C_i^{\mathrm{TT}}=\prod_{j>i}I_j,
\]
where \(\mu_i\) and \(\tau_i\) are the actual Tucker and TT truncation ranks after accounting for the local matrix dimensions.

For a dense \(m\times n\) matrix, a full thin SVD costs
\[
C_{\mathrm{detSVD}}(m,n)=\mathcal{O}\bigl(mn\min(m,n)\bigr).
\]
Thus, deterministic T3-SVD has complexity
\begin{equation}
	C_{\mathrm{det}}
	=
	\mathcal{O}\Bigg(
	\sum_{i=1}^{N}
	I_i C_i^{\mathrm{Tucker}}\min(I_i,C_i^{\mathrm{Tucker}})
	+
	\sum_{i=1}^{N-1}
	R_i^{\mathrm{TT}} C_i^{\mathrm{TT}}\min(R_i^{\mathrm{TT}},C_i^{\mathrm{TT}})
	\Bigg),
\end{equation}
which simplifies to
\begin{equation}
	C_{\mathrm{det}}
	=
	\mathcal{O}\left(
	\sum_{i=1}^{N} I_i^2 C_i^{\mathrm{Tucker}}
	+
	\sum_{i=1}^{N-1} (R_i^{\mathrm{TT}})^2 C_i^{\mathrm{TT}}
	\right)
\end{equation}
when \(I_i\le C_i^{\mathrm{Tucker}}\) and \(R_i^{\mathrm{TT}}\le C_i^{\mathrm{TT}}\).

For randomized SVD, let \(k_s\) be the target rank at step \(s\) (\(k_s=\mu_i\) for Tucker steps and \(k_s=\tau_i\) for TT steps), and let \(l_s=\min\bigl(k_s+p,\min(m_s,n_s)\bigr)\) be the sketch size. With \(q\) power iterations and QR reorthogonalization, one step costs
\begin{equation}
	C_{\mathrm{rSVD},s}
	=
	\mathcal{O}\left(
	(2q+2)m_sn_sl_s
	+
	(q+1)m_sl_s^2
	+
	n_sl_s^2
	\right),
\end{equation}
where the first term accounts for the initial projection and \(q\) power iterations, the second for the \((q+1)\) QR factorizations, and the third for the reduced SVD.

For the pure randomized version, which applies randomized SVD at all \(2N-1\) steps,
\begin{equation}
	C_{\mathrm{forced}}
	=
	\mathcal{O}\left(
	\sum_{s=1}^{2N-1}
	C_{\mathrm{rSVD},s}
	\right).
\end{equation}
For the hybrid version,
\begin{equation}
	C_{\mathrm{hybrid}}
	=
	\mathcal{O}\Bigg(
	\sum_{s=1}^{2N-1}
	\Big[
	\chi_s C_{\mathrm{rSVD},s}
	+(1-\chi_s)C_{\mathrm{detSVD}}(m_s,n_s)
	\Big]
	\Bigg),
\end{equation}
where \(\chi_s=1\) if randomized SVD is executed at step \(s\), and \(\chi_s=0\) otherwise.

When \(l_s\ll\min(m_s,n_s)\), randomized SVD substantially reduces the cost compared with full SVD. However, as the decomposition progresses, the local matrices shrink due to preceding truncations. Once \(l_s\) is no longer sufficiently smaller than \(\min(m_s,n_s)\), the overhead of random projection, QR factorization, and the reduced SVD may offset the benefit. This motivates the hybrid fallback strategy.

Finally, let \(P=\prod_{k=1}^{N}I_k\) denote the number of entries of the original dense tensor. Both deterministic and randomized implementations store the input or current residual tensor, requiring \(\mathcal{O}(P)\) storage. At a randomized SVD step, the additional workspace consists of the sketch \(\boldsymbol{\Omega}\in\mathbb{R}^{n_s\times l_s}\), the projected matrix \(\mathbf{Y}\in\mathbb{R}^{m_s\times l_s}\), and the QR/SVD intermediates. Since power iterations are sequential, the peak workspace does not grow with \(q\). Hence,
\begin{equation}
	M_{\mathrm{rand}}
	=
	\mathcal{O}\left(
	P+
	\max_s\{m_sl_s+n_sl_s+l_s^2\}
	+
	M_{\mathrm{factors}}
	\right),
\end{equation}
where \(M_{\mathrm{factors}}\) is the storage of the output Tucker factors and TT cores. Thus, randomized SVD reduces the SVD related workspace when $l_s\ll\min(m_s,n_s)$, while the overall memory requirement of a dense tensor implementation remains dominated by the storage of the input or residual tensor and the output factors.

\section{Numerical Experiments}
\label{sec:Numerical Experiments}

All experiments were performed on a laptop equipped with an AMD Athlon Silver 3050U (2.30 GHz) processor and 8 GB of memory. The algorithms were implemented in Python using NumPy and SciPy on a CPU. For each set of experiments, all methods utilized identical input tensors, truncation ranks, and data types.

Except for the parameter sensitivity experiments, the randomized methods employed the hybrid mode, which reverts to deterministic SVD when the local matrices are small or when the random projection dimension approaches the effective matrix dimension. To investigate the influence of the purely randomized parameters, the parameter sensitivity experiments adopted the forced mode, disabling the deterministic fallback.

Each configuration was run 10 times. The reported runtime is the median over the 10 runs, and the error bars represent the interquartile range (IQR) or the standard deviation of the runtimes.

The relative Frobenius reconstruction error is defined as
\begin{equation}
\operatorname{RelErr}_F
=
\frac{\|\mathcal{T}-\widehat{\mathcal{T}}\|_F}
{\|\mathcal{T}\|_F}.
\end{equation}

\subsection{Test Examples}
In this section, we briefly introduce several test tensors from synthetic, which will be utilized in the subsequent sections.

\begin{example}\label{ex:smoooth_tensor}
The following two tensors are obtained by discretizing two smooth functions, respectively, as follows:
\begin{align}
	\mathcal{A}(i_1, i_2, i_3, i_4, i_5) &= \sin \sqrt{\sum_{k=1}^{5} \left( \frac{i_k - 1}{I - 1} \right)^2}, \\
	\mathcal{B}(i_1, i_2, i_3, i_4, i_5) &= \frac{I- 1}{I+ i_1 + i_2 + i_3 + i_4 + i_5},
\end{align}
where $i_1, i_2, i_3, i_4, i_5 \in \{1, 2, \ldots, 40\}$, $I$ is the mode size.
\end{example}

\begin{example}
	\label{ex:randomized_tensor}
	We construct a fourth-order tensor \(\mathcal{C} \in \mathbb{R}^{100\times100\times100\times100}\) by adding noise to a low-rank Tucker tensor. First, we define the noise-free tensor as
	\begin{equation}
		\mathcal{C}_0
		= \mathcal{G}\times_1\mathbf{U}_1
		\times_2\mathbf{U}_2
		\times_3\mathbf{U}_3
		\times_4\mathbf{U}_4,
	\end{equation}
	where the core tensor \(\mathcal{G}\in\mathbb{R}^{10\times10\times10\times10}\) has independent standard normal entries. For each \(i=1,\ldots,4\), the factor matrix \(\mathbf{U}_i\in\mathbb{R}^{100\times10}\) is obtained from the thin QR factorization \(\mathbf{Z}_i=\mathbf{U}_i\mathbf{R}_i\) of a Gaussian matrix \(\mathbf{Z}_i\). 
	
	To obtain the final tensor \(\mathcal{C}\), we introduce a noise tensor \(\mathcal{N}\) scaled by a factor \(\delta\),
	\begin{equation}
		\mathcal{C}=\mathcal{C}_0+\mathcal{N},
		\qquad
		\mathcal{N}
		= \delta\,\frac{\|\mathcal{C}_0\|_F}{\|\mathcal{E}\|_F}\,
		\mathcal{E},
	\end{equation}
	where \(\mathcal{E}\) is a Gaussian tensor of the same size. This ensures a relative noise level \(\|\mathcal{N}\|_F/\|\mathcal{C}_0\|_F=\delta\). We set \(\delta=(10^{-2}, 10^{-3})\)  in the noisy cases, and \(\mathcal{N}=0\) in the noise-free case.
\end{example}

\begin{example}
	\label{ex:sym_tensor}
	Let $\mathcal{T}\in\mathbb{R}^{I\times I\times I\times I\times J}$
	be a fifth-order tensor with i.i.d. standard normal entries.
	Its symmetrization with respect to the first four modes is defined by
	\[
	\mathcal{T}_{\mathrm{sym}}[i_1,i_2,i_3,i_4,j]
	:=\frac{1}{4!}\sum_{\pi\in S_4}
	\mathcal{T}[i_{\pi(1)},i_{\pi(2)},i_{\pi(3)},i_{\pi(4)},j],
	\]
	where $S_4$ denotes the set of all permutations of $\{1,2,3,4\}$.
	Let \[\mathbf{C}=\operatorname{diag}(1,2^{-2},\cdots,I^{-2})
	\in\mathbb{R}^{I\times I},\]
    whose diagonal entries exhibit power-law decay. We construct the target tensor as
	\begin{equation}
		\mathcal{D}
		=\mathcal{T}_{\mathrm{sym}}
		\times_1\mathbf{C}\times_2\mathbf{C}
		\times_3\mathbf{C}\times_4\mathbf{C},
	\end{equation}
	where $\times_n$ denotes the mode-$n$ tensor--matrix product.
	The resulting tensor remains symmetric in its first four modes.
\end{example}

\subsection{Influence of Randomization Parameters}

To investigate the influence of the oversampling parameter and the power iteration count, we consider Example~\ref{ex:smoooth_tensor} two fifth-order smooth tensors.
In this experiment, the Tucker ranks is fixed at $8$ and TT ranks is fixed at $8$, and we take $I=10,\ldots,45$. the remaining experimental parameters are fixed, and the following two sets of experiments are conducted:
\[
p=5,\quad q\in\{0,1,2,3\};
\qquad
q=1,\quad p\in\{5,10,15\}.
\]
The parameter sensitivity experiments employ forced randomized SVD.

\begin{figure}[htbp]
	\centering
	\includegraphics[width=0.98\textwidth]
	{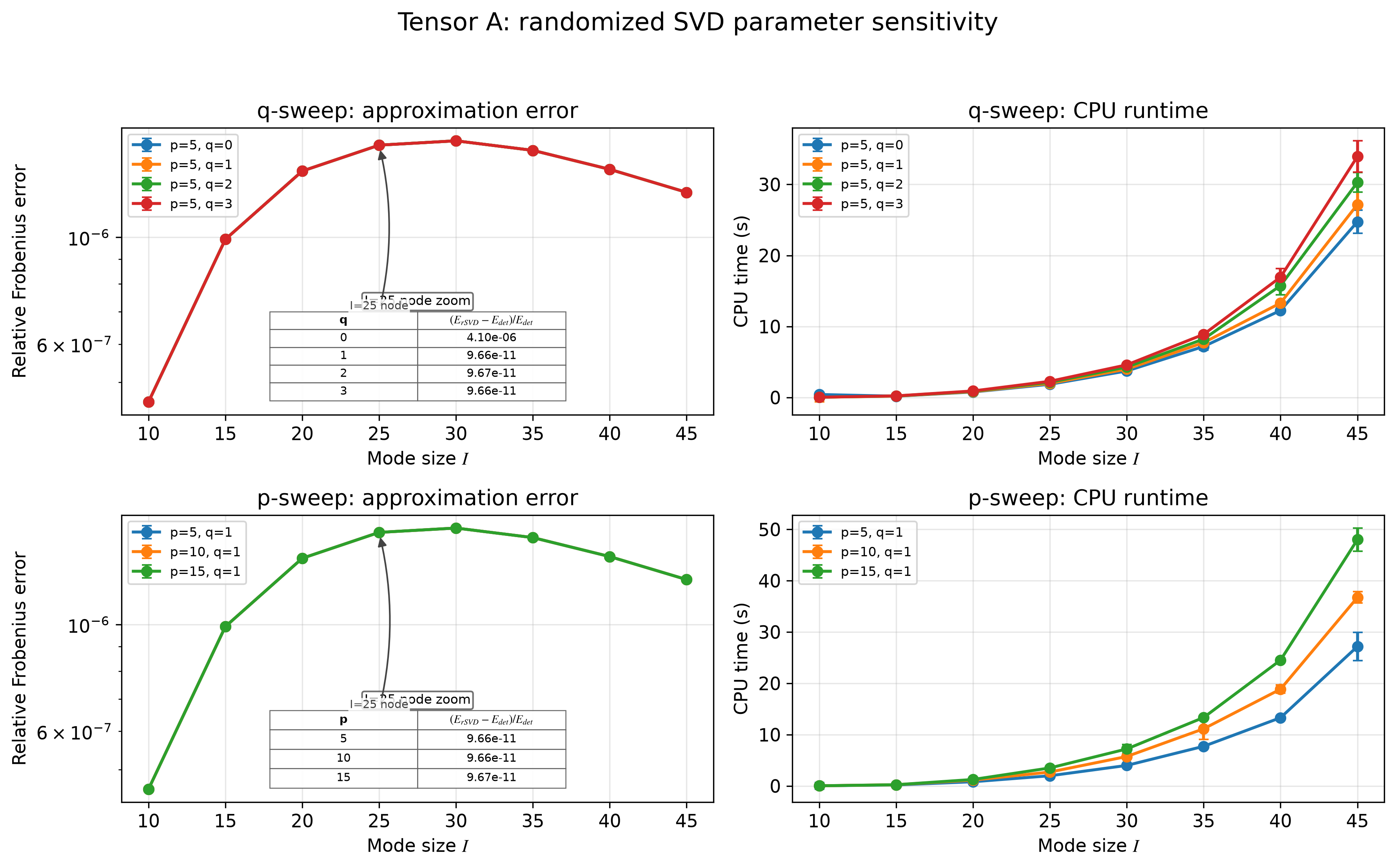}
	\caption{Parameter sensitivity of the forced randomized SVD scheme on the smooth tensor $\mathcal{A}$. The top row shows the approximation error and CPU runtime for different power iteration numbers $q$, while the bottom row shows the corresponding results for different oversampling parameters $p$.}
	\label{fig:smooth_a_pq}
\end{figure}

\begin{figure}[htbp]
	\centering
	\includegraphics[width=0.98\textwidth]
	{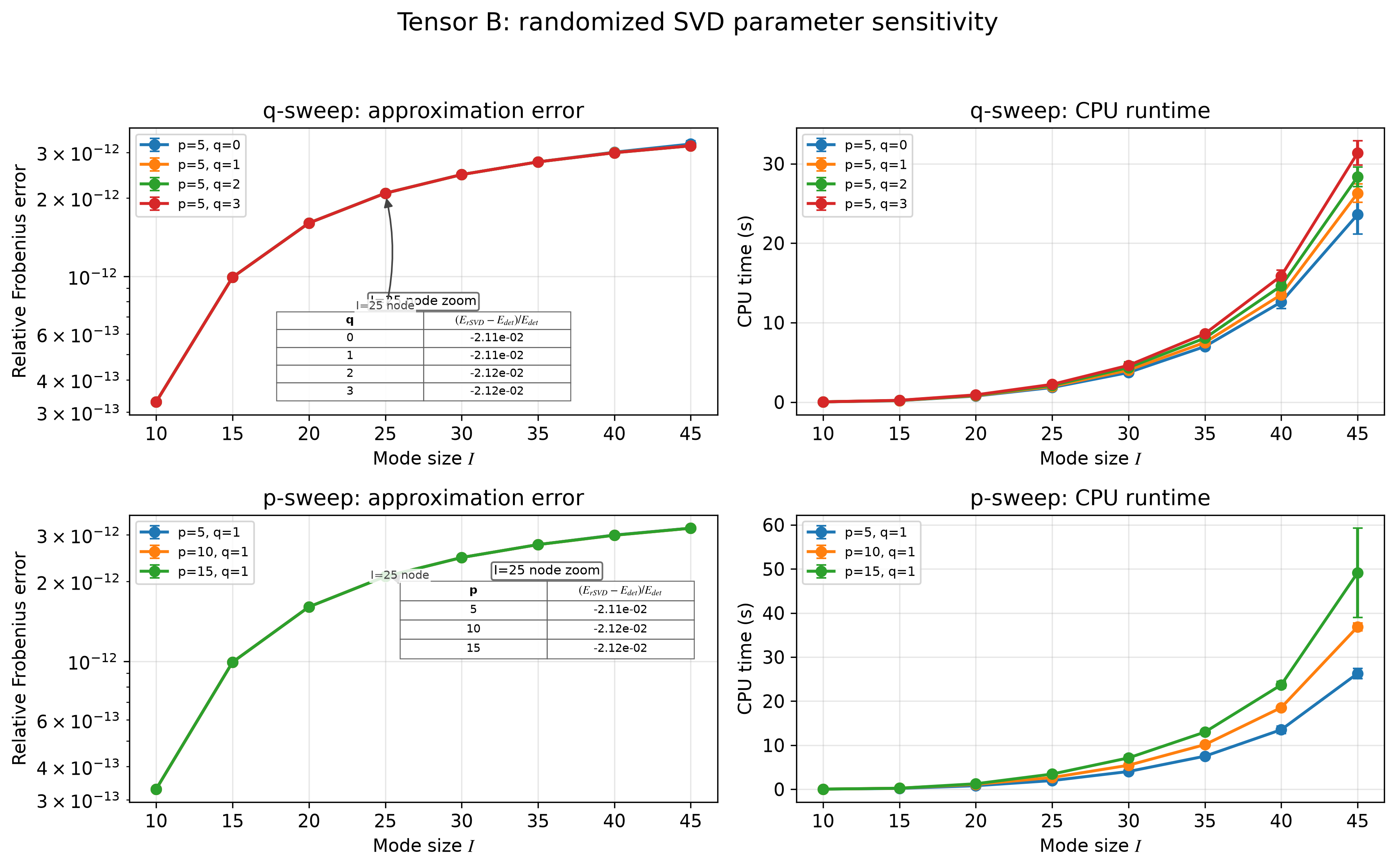}
	\caption{Parameter sensitivity of the forced randomized SVD scheme on the smooth tensor $\mathcal{B}$. The top row shows the approximation error and CPU runtime for different power iteration numbers $q$, while the bottom row shows the corresponding results for different oversampling parameters $p$.}
	\label{fig:smooth_b_pq}
\end{figure}

As shown in Figures~\ref{fig:smooth_a_pq} and~\ref{fig:smooth_b_pq}, the oversampling parameter $p$ and the power iteration count $q$ have a limited effect on the final T3 reconstruction error. For tensor $\mathcal{A}$, the error curves nearly coincide, with the $q=0$ case slightly larger than $q\ge 1$ throughout the scanned range but still
negligible compared with the truncation error. For tensor $\mathcal{B}$, all combinations give errors of the same order of magnitude, with differences within about $2\%$ of the deterministic result.

This indicates that, for the smooth tensors and fixed Tucker/TT ranks considered here, the final error is dominated by truncation, while the influence of the randomized range approximation is secondary: several orders of magnitude smaller for $\mathcal{A}$ and within a few percent for $\mathcal{B}$. By contrast, computational cost grows with $p$ or $q$, due to larger sketch matrices or additional multiplications and orthogonalization, especially for larger $I$. We therefore adopt $(p,q)=(5,0)$ as the default when efficiency is prioritized, and recommend $q\ge 1$ only when a tighter error tolerance or a tensor with slower spectral decay requires it.

\subsection{Hybrid-Fallback Performance}

We consider the fifth-order random tensor in Example~\ref{ex:sym_tensor} with $J=I$. The mode size is varied as $I=20,25,\ldots,45$. The Tucker rank and TT rank are fixed at $6$ and $4$, respectively, and each experiment is repeated ten times. We compare deterministic T3-SVD with the hybrid and forced variants of T3-rSVD using $(p,q)=(5,0)$ and $(p,q)=(10,1)$.

\begin{figure}[!htbp]
	\centering
	\includegraphics[width=0.98\textwidth]
	{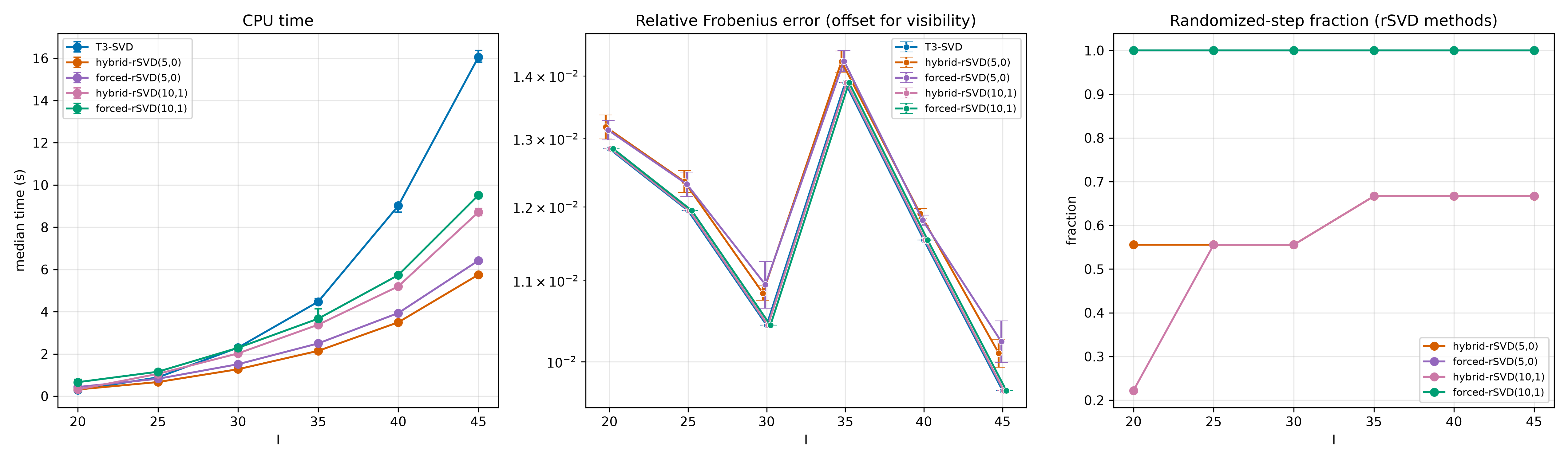}
	\caption{
		Scaling experiment on the fifth-order random tensor.
		The left panel reports the median CPU time with the interquartile range.
		The middle panel shows the relative Frobenius error with its standard
		deviation; horizontal offsets are introduced only for visibility.
		The right panel reports the fraction of randomized SVD steps for the randomized methods.
	}
	\label{fig:random_tensor_scaling}
\end{figure}

Figure~\ref{fig:random_tensor_scaling} compares the computational cost, approximation accuracy, and the use of different strategies in the randomized steps. The left panel shows that the CPU time of deterministic T3-SVD grows most rapidly with the tensor dimension, whereas the randomized variants exhibit much flatter growth, indicating a clear computational advantage at large scales.

Moreover, the hybrid strategy consistently outperforms its corresponding forced variant in runtime. By dynamically reverting to deterministic SVD when local matrices are unsuitable for randomization, the hybrid mode avoids the redundant overhead of applying randomized SVD at every step.

The middle panel shows that the approximation accuracy is largely preserved. The configurations with $(p,q)=(10,1)$ produce error curves that almost perfectly overlap with the deterministic baseline. Even for the lighter setting $(p,q)=(5,0)$, the hybrid and forced variants remain within the same order of magnitude as the deterministic method, with the hybrid mode slightly more accurate. Thus, the hybrid strategy accelerates computation while helping stabilize numerical precision.

The right panel reports the actual proportion of randomized SVD steps. The forced variants maintain a ratio of $1$, whereas the hybrid variants revert to deterministic SVD whenever the fallback conditions are met. Their randomized-step ratios increase with \(I\) but remain below $1$, indicating that a significant portion of steps still uses deterministic SVD. As the problem size grows, this ratio gradually stabilizes, reflecting the adaptive nature of the hybrid strategy in balancing efficiency and accuracy.

\begin{table}[htbp]
	\centering
	\caption{
		Comparison of hybrid and forced randomized T3-SVD methods on the
		fifth-order random tensor at $N=45$.
	}
	\begin{tabular}{lccc}
		\hline
		Method & CPU time (s) &
		Rel. \(\|\cdot\|_F\) Error & Randomized-step ratio \\
		\hline
		T3-SVD
		& 16.06 & $9.666\times10^{-3}$ & -- \\
		
		hybrid-rSVD$(5,0)$
		& 5.75 & $1.010\times10^{-2}$ & 0.667 \\
		
		forced-rSVD$(5,0)$
		& 6.42 & $1.024\times10^{-2}$ & 1.000 \\
		
		hybrid-rSVD$(10,1)$
		& 8.72 & $9.666\times10^{-3}$ & 0.667 \\
		
		forced-rSVD$(10,1)$
		& 9.52 & $9.666\times10^{-3}$ & 1.000 \\
		\hline
	\end{tabular}
	\label{tab:hybrid_forced}
\end{table}

\subsection{Accuracy--Efficiency Comparison of T3 and TT-Based Methods}
\label{sec:comparison_tt_tucker}

To demonstrate the advantages of the T3 framework, we conduct a baseline comparison on the smooth tensors defined in Example~\ref{ex:smoooth_tensor}. We compare our randomized T3-rSVD against the deterministic T3-SVD, the TT-SVD, the randomized TT-SVD (randTT-SVD) \cite{huber_randomized_2017}, and the PSTT method \cite{shi_parallel_2023}. We also compare our method with the sequential Tucker-TT approach, which first applies a Tucker decomposition to the tensor and then performs a TT decomposition on the resulting core tensor.

To ensure a fair comparison, we adopt a parameter-matching strategy. We fix the Tucker ranks and TT ranks of the deterministic T3-SVD at \(\mu_i=8\) and \(\tau_i=8\), respectively. For the pure TT-based methods (TT-SVD, randTT-SVD, and PSTT), we adjust their TT ranks so that their total storage, i.e., the number of parameters, is approximately equal to that of T3-SVD. The Tucker-TT method uses the same ranks as the deterministic T3-SVD. This ensures that the observed performance differences stem entirely from the structural properties of the decompositions and the randomization, rather than from a mismatch in model capacity.

\begin{figure}[htbp]
	\centering
	\includegraphics[width=0.98\textwidth]
	{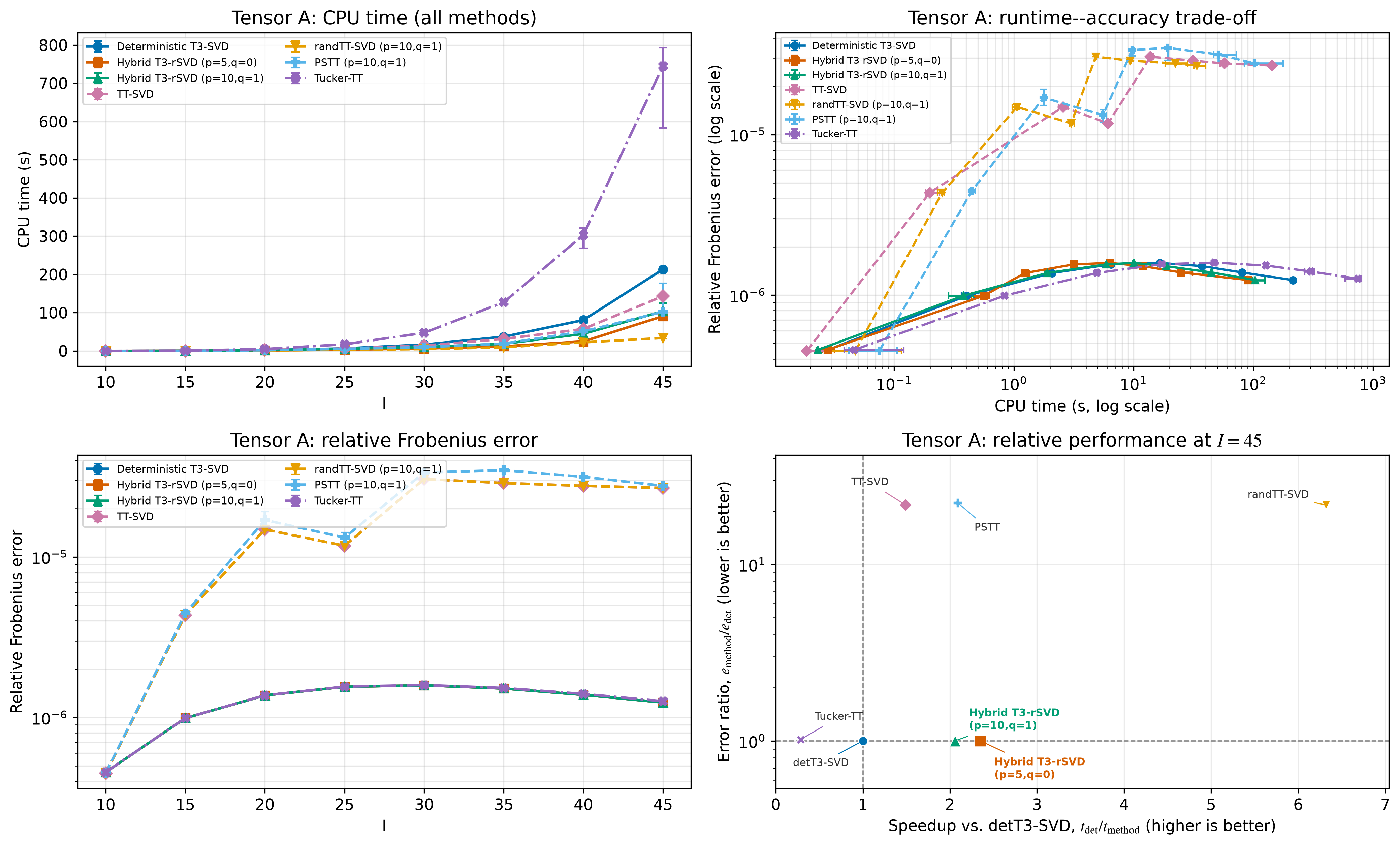}
	\caption{
		Comparison of T3, TT, and sequential Tucker-TT methods on Tensor \(\mathcal{A}\) as \(I\) increases. 
    	Top: CPU runtime and runtime-accuracy trade-off. 
    	Bottom: Relative Frobenius error and relative performance at $I=45$. 
		All baseline methods are parameter-matched to the T3-SVD.
	}
	\label{fig:tensor_a_comparison}
\end{figure}

\begin{figure}[htbp]
	\centering
	\includegraphics[width=0.98\textwidth]
	{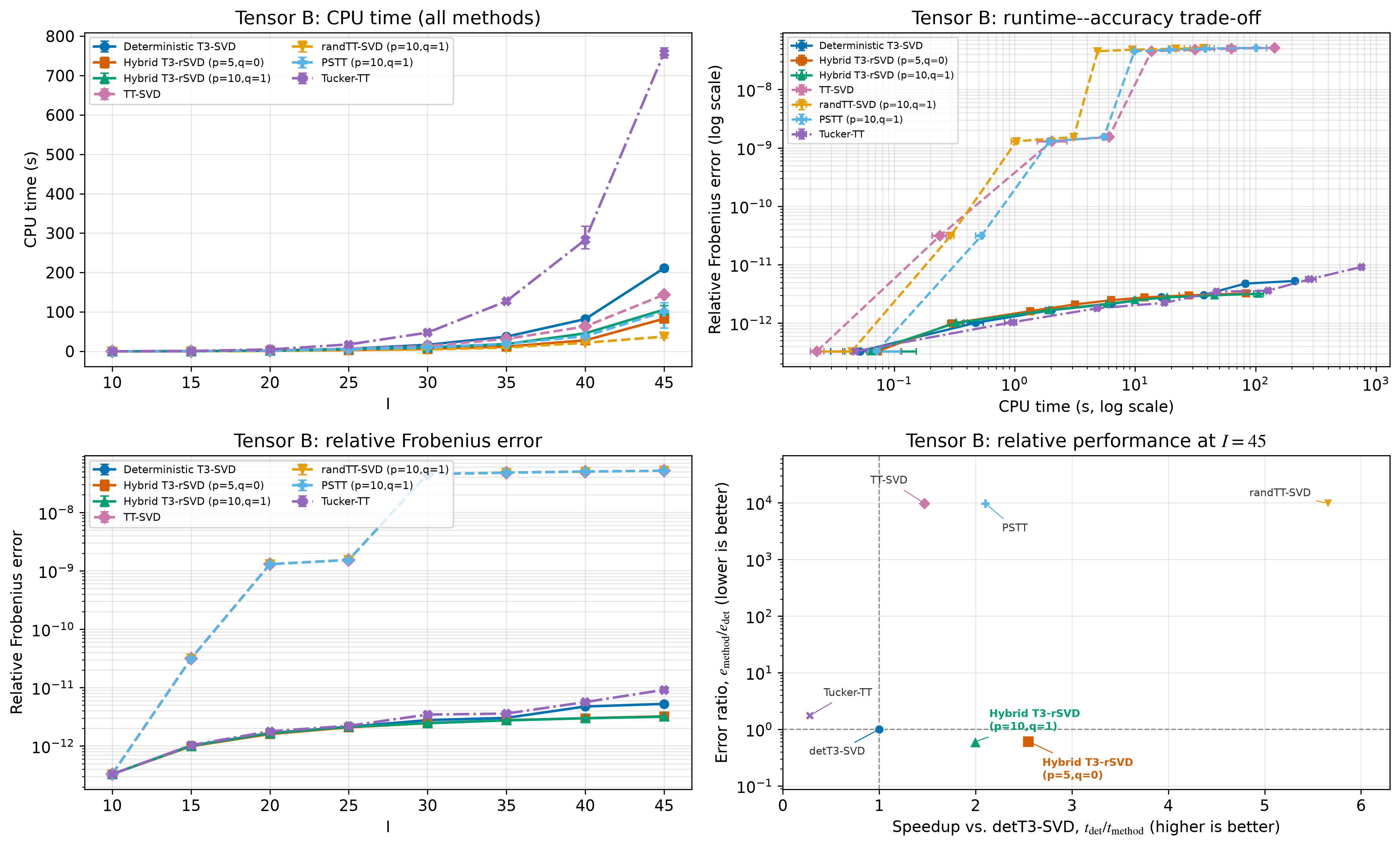}
	\caption{
		Comparison of T3, TT, and sequential Tucker-TT methods on Tensor \(\mathcal{B}\) as \(N\) increases. 
		Top: CPU runtime and runtime-accuracy trade-off. 
		Bottom: Relative Frobenius error and relative performance at $I=45$. 
		All baseline methods are parameter-matched to the T3-SVD.
	}
	\label{fig:tensor_b_comparison}
\end{figure}

For the randomized methods, we use the hybrid fallback criteria described in Section~\ref{subsec:hybrid_fallback}. Specifically, for both tensors, hybrid T3-rSVD uses the sketch-size threshold \(\alpha=2/3\) for \((p,q)=(5,0)\) and \(\alpha=1/2\) for \((p,q)=(10,1)\). A local \(m\times n\) matrix is factored by deterministic SVD if the sketch width satisfies \(\ell\geq\alpha\min(m,n)\), or if \(\max(m,n)\leq m_0\), where \(m_0=128\) for both configurations. The separate target-rank criterion governed by \(\beta\) is disabled in this experiment.
Figures~\ref{fig:tensor_a_comparison} and~\ref{fig:tensor_b_comparison} present the CPU runtime and relative Frobenius error as the tensor dimension \(I\) increases from 10 to 45. The detailed numerical values for the CPU times and relative errors are provided in Appendix~\ref{app:tables}.

The upper-left panels report the median runtime as the common mode size $I$ increases. Tucker-TT first computes a Tucker decomposition and then applies TT-SVD to the Tucker core. It has the longest runtime at larger mode sizes. The alternating T3 scheme progressively compresses the intermediate tensors, reducing the size of subsequent matrix factorizations. The runtime of det T3-SVD still grows rapidly because it uses deterministic SVD at each step. Hybrid T3-rSVD reduces this cost by applying randomized SVD selectively and retaining deterministic fallback. At $I=45$, both hybrid configurations achieve roughly twofold or greater speedups over detT3-SVD on both tensors.

The lower-left panels report the mean relative Frobenius error. Both hybrid configurations closely match the accuracy of detT3-SVD on Tensor~$\mathcal{A}$ and yield lower errors on Tensor~$\mathcal{B}$ at the largest tested size. At the same representation size as Tucker-TT, Hybrid T3-rSVD with $(p,q)=(5,0)$ is eight to nine times as fast at $I=45$, with comparable error on Tensor~$\mathcal{A}$ and lower error on Tensor~$\mathcal{B}$. At the smallest mode size, all methods achieve similar errors. As the mode size increases, the alternating T3 methods achieve substantially lower errors than the pure TT methods under approximately matched storage budgets, with a wider separation on Tensor~$\mathcal{B}$.

The upper-right panels show the runtime--accuracy trade-off across the tested sizes. The lower-right panels compare all seven methods at $I=45$, with det T3-SVD at $(1,1)$ and points farther to the right and lower down indicating faster runtimes and smaller errors, respectively. Hybrid T3-rSVD with $(p,q)=(5,0)$ is faster and more accurate than TT-SVD on both tensors. It also achieves substantially smaller errors than PSTT at comparable runtimes. Rand TT-SVD has the shortest median runtime on both tensors, while Hybrid T3-rSVD achieves substantially lower reconstruction errors, especially on Tensor~B.

\subsection{Influence of Noise and Rank Parameters}

We consider the fourth-order noisy Tucker tensor in Example~\ref{ex:randomized_tensor}, where $\mathbf{U}_i\in\mathbb{R}^{100\times 10}$ have orthonormal columns.

For the randomized methods, the hybrid T3-rSVD uses the sketch-size threshold \(\alpha=1\) for \((p,q)=(5,0)\) and \(\alpha=2/3\) for \((p,q)=(10,1)\). For a local \(m\times n\) matrix, the method falls back to deterministic SVD when \(\ell\geq\alpha\min(m,n)\) or \(\max(m,n)\leq 16\). The separate target-rank criterion governed by \(\beta\) is disabled. The forced-randomized variants use the same \((p,q)\) configurations with the deterministic fallback disabled.

\begin{figure}[htbp]
	\centering
	\includegraphics[width=0.98\textwidth]
	{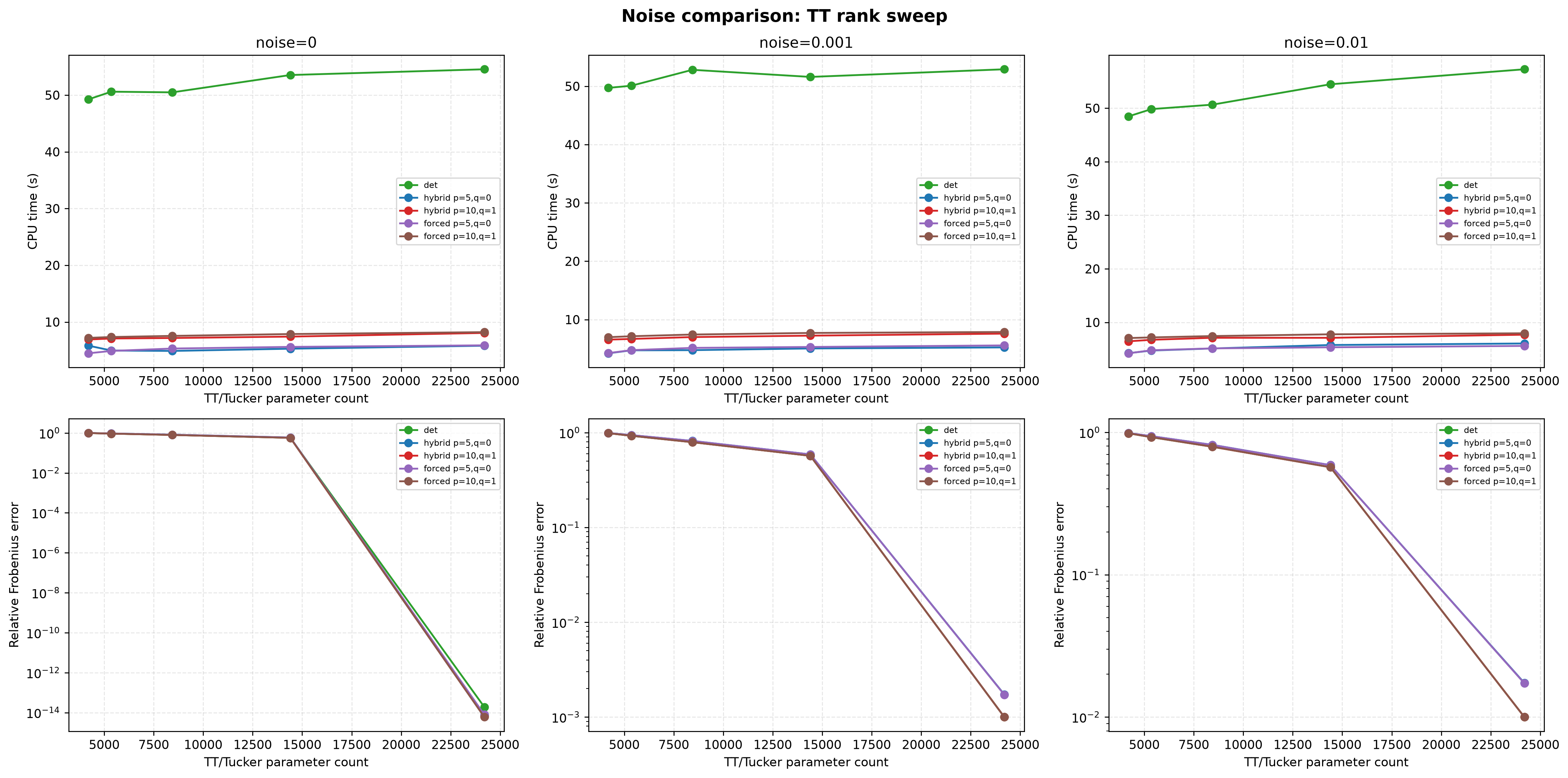}
	\caption{
		Influence of the TT rank on the runtime and relative Frobenius error of T3-SVD and T3-rSVD under different noise levels.
	}
	\label{fig:noise_tt_rank}
\end{figure}

First, the Tucker rank is fixed while the TT rank is varied. The experimental results are shown in Figure~\ref{fig:noise_tt_rank}.

In the region where the TT rank is small, the reconstruction error is high, indicating that TT truncation is the primary source of error. As the TT rank increases, the relative Frobenius error decreases significantly. When the TT rank is sufficiently large, the error approaches machine precision in the noiseless case, whereas the error is constrained by the input noise level in the noisy cases.

The error curves of the different methods are generally close, indicating that the error introduced by randomized SVD in this experiment is smaller than the TT truncation error. Regarding the runtime, the randomized methods are overall lower than the deterministic method, but there are relatively large local fluctuations in the small-rank region. This is because fixed system overheads account for a high proportion when the problem size is small.

\begin{figure}[htbp]
	\centering
	\includegraphics[width=0.98\textwidth]
	{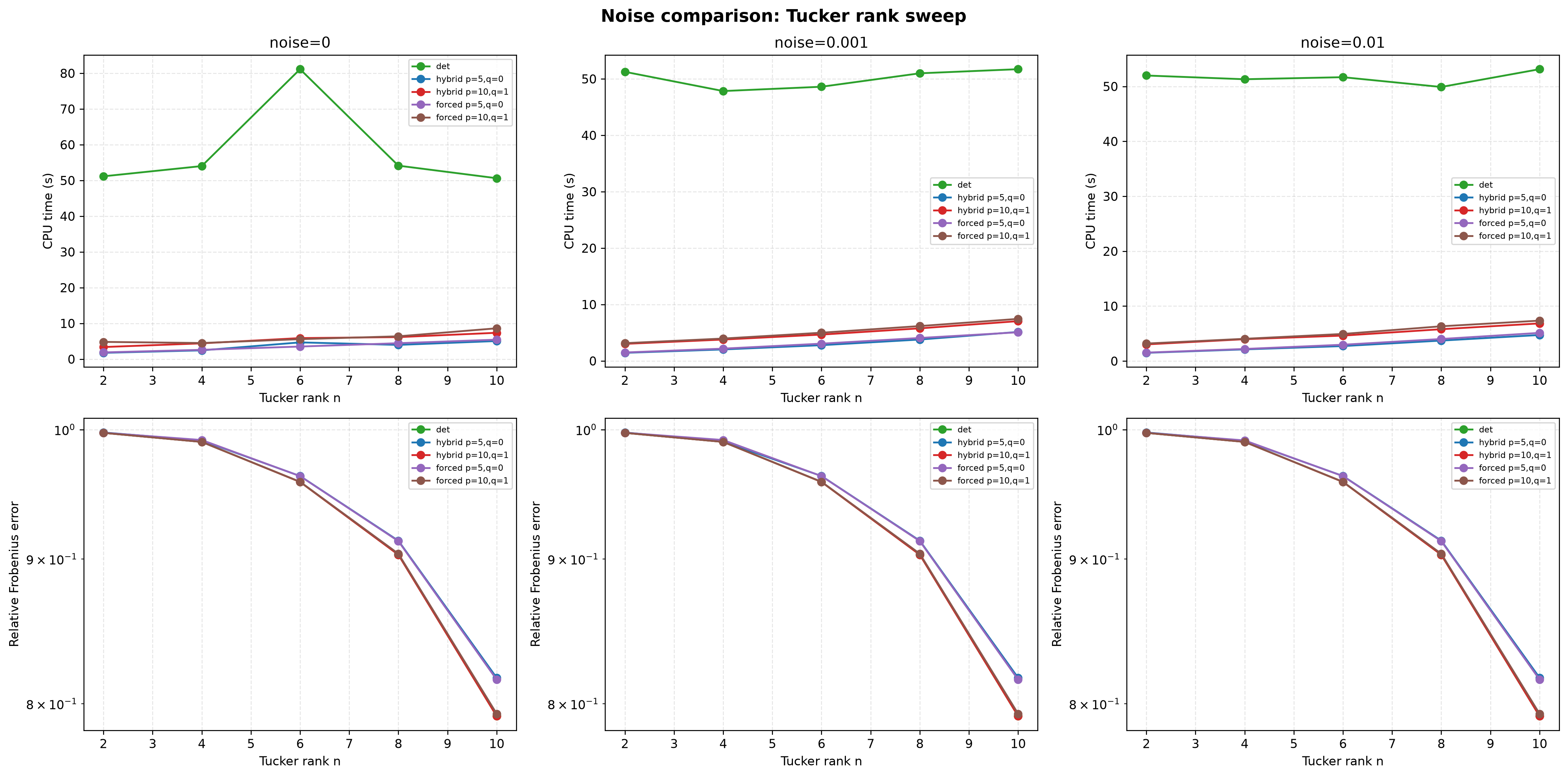}
	\caption{
		Influence of the Tucker rank on the runtime and relative Frobenius error of T3-SVD and T3-rSVD under different noise levels.
	}
	\label{fig:noise_tucker_rank}
\end{figure}

Second, the TT rank is fixed while the Tucker rank is varied. The experimental results are shown in Figure~\ref{fig:noise_tucker_rank}.

Compared with the TT rank experiment, the influence of the Tucker rank on the reconstruction error is also pronounced. As the Tucker rank increases from $2$ to $10$, the relative Frobenius error decreases gradually but remains at a relatively high level within the current test range. This indicates that a substantial amount of information has already been lost during the Tucker truncation stage, and these components cannot be recovered by subsequently increasing the TT rank.

The error curves under the three noise levels are generally close, indicating that within the current Tucker rank range, the Tucker truncation error remains significantly larger than the input noise error. Therefore, the Tucker rank is the primary factor limiting the final reconstruction accuracy in this experiment.

Combining the TT rank and Tucker rank experiments, it can be concluded that the Tucker rank governs the degree of information retention in the original tensor subspace, while the TT rank controls the further compression error of the Tucker core. The two types of rank parameters should be selected jointly; merely increasing the TT rank cannot compensate for an overly small Tucker rank.

\section{Conclusion}
\label{sec:conclusion}

This paper proposed T3-rSVD, a randomized Tucker Tensor Train decomposition that incorporates randomized SVD into the alternating Tucker--TT framework. Deterministic Frobenius-norm error bounds were established for the randomized range construction and the resulting approximation.

Numerical experiments show that T3-rSVD can substantially reduce the computational cost of deterministic T3-SVD while maintaining comparable accuracy in the tested cases. The hybrid strategy improves efficiency by switching to deterministic SVD when randomization is unsuitable. Under approximately matched storage budgets, T3-based methods achieved favorable accuracy--efficiency trade-offs compared with TT-based and sequential Tucker--TT methods. The experiments also show that Tucker and TT ranks affect different sources of error and should be selected jointly.

The current method requires prescribed Tucker and TT ranks and mainly targets dense tensors with standard random test matrices. Future work will consider rank-adaptive algorithms, structured random matrices, and applications to sparse, streaming, and out-of-core tensor data.

\appendix

\section{Proofs and Additional Error Bounds for Randomized SVD}
\label{app:rsvd_bounds}

This section provides detailed proofs and additional error bounds
for the randomized SVD procedure considered in the main article.
We first prove Theorems~4.1 and~4.2 of the main article, which
establish deterministic Frobenius-norm error bounds for the
randomized range approximation and the final rank-$k$
approximation, respectively.
For standard Gaussian test matrices, we then derive an expected
squared Frobenius-error bound and a corresponding probability
bound obtained using Markov's inequality.
These single-matrix estimates form the basis of the local error
analysis for T3-rSVD in Section~\ref{app:local_matrix_error}.
Unless otherwise stated, we use the notation introduced in
Section~4.1 of the main article.
\subsection{The Proof of Theorem 4.1}
\label{app:the proof of section 4.1}
\begin{proof}
	Exploiting the unitary invariance of the Frobenius norm, we perform the singular value decomposition $\mathbf{A}=\mathbf{U}\boldsymbol{\Sigma}\mathbf{V}^{T}$ and partition the matrices according to the first $k$ singular values/vectors and the remaining components. We define
	\begin{equation}
		\mathbf{A}'
		=
		\mathbf{U}^{T}\mathbf{A}
		=
		\begin{bmatrix}
			\boldsymbol{\Sigma}_1\mathbf{V}_1^{T}\\
			\boldsymbol{\Sigma}_2\mathbf{V}_2^{T}
		\end{bmatrix},
	\end{equation}
	and
	\begin{equation}
		\mathbf{Y}'
		=
		\mathbf{U}^{T}\mathbf{Y}
		=
		\begin{bmatrix}
			\boldsymbol{\Sigma}_1^{2q+1}\boldsymbol{\Omega}_1\\
			\boldsymbol{\Sigma}_2^{2q+1}\boldsymbol{\Omega}_2
		\end{bmatrix},
	\end{equation}
	where $\boldsymbol{\Sigma}_1\in\mathbb{R}^{k\times k}$, $\boldsymbol{\Sigma}_2\in\mathbb{R}^{(n-k)\times (n-k)}$, $\boldsymbol{\Omega}_1\in\mathbb{R}^{k\times\ell}$, and $\boldsymbol{\Omega}_2\in\mathbb{R}^{(n-k)\times\ell}$.
	
	We assume $\boldsymbol{\Omega}_1$ has full row rank. Since $\boldsymbol{\Omega}$ is a random Gaussian matrix, this event holds with probability 1. In this case, $\boldsymbol{\Omega}_1\boldsymbol{\Omega}_1^{\dagger}= \mathbf{I}_k$.
	
	Referring to the deterministic subspace construction in \cite[Theorem 9.1]{Halko2011}, we define $\mathbf{Z}_q := \mathbf{Y}' \boldsymbol{\Omega}_1^{\dagger} \boldsymbol{\Sigma}_1^{-(2q+1)}$.
	
	Substituting the block form of $\mathbf{Y}'$ and utilizing $\boldsymbol{\Omega}_1\boldsymbol{\Omega}_1^{\dagger}=\mathbf{I}_k$, we obtain
	\begin{equation}
		\mathbf{Z}_q
		=
		\begin{bmatrix}
			\boldsymbol{\Sigma}_1^{2q+1}\boldsymbol{\Omega}_1
			\boldsymbol{\Omega}_1^{\dagger}
			\boldsymbol{\Sigma}_1^{-(2q+1)}\\
			\boldsymbol{\Sigma}_2^{2q+1}\boldsymbol{\Omega}_2
			\boldsymbol{\Omega}_1^{\dagger}
			\boldsymbol{\Sigma}_1^{-(2q+1)}
		\end{bmatrix}
		=
		\begin{bmatrix}
			\mathbf{I}_k\\
			\mathbf{F}_q
		\end{bmatrix},
	\end{equation}
	where $\mathbf{F}_q = \boldsymbol{\Sigma}_2^{2q+1} \boldsymbol{\Omega}_2 \boldsymbol{\Omega}_1^{\dagger} \boldsymbol{\Sigma}_1^{-(2q+1)}$.
	\label{eq:Fq_def}
	
	Since $\mathbf{Z}_q$ is a right-multiplicative linear transformation of $\mathbf{Y}'$, we have $\operatorname{range}(\mathbf{Z}_q) \subseteq \operatorname{range}(\mathbf{Y}')$. As a larger subspace yields a monotonically non-increasing orthogonal projection error, it follows that $\| (\mathbf{I}-\mathbf{P}_{\mathbf{Y}'}) \mathbf{A}' \|_F \leq \| (\mathbf{I}-\mathbf{P}_{\mathbf{Z}_q}) \mathbf{A}' \|_F$.
	
	On the other hand, by the best Frobenius norm approximation property of orthogonal projections in a given subspace, for any matrix $\mathbf{X}$ satisfying $\mathbf{Z}_q\mathbf{X}\in\operatorname{range}(\mathbf{Z}_q)$, we have $\| (\mathbf{I}-\mathbf{P}_{\mathbf{Z}_q}) \mathbf{A}' \|_F \leq \| \mathbf{A}'-\mathbf{Z}_q\mathbf{X} \|_F$. Taking $\mathbf{X} = \boldsymbol{\Sigma}_1\mathbf{V}_1^{T}$ and noting that the column space of $\mathbf{Z}_q\mathbf{X}$ is contained in $\operatorname{range}(\mathbf{Z}_q)$, the above inequality holds. Substituting the block forms of $\mathbf{Z}_q$ and $\mathbf{A}'$, we get
	\begin{equation}
		\mathbf{A}'-\mathbf{Z}_q\mathbf{X}
		=
		\begin{bmatrix}
			\boldsymbol{\Sigma}_1\mathbf{V}_1^{T}
			-
			\boldsymbol{\Sigma}_1\mathbf{V}_1^{T}\\
			\boldsymbol{\Sigma}_2\mathbf{V}_2^{T}
			-
			\mathbf{F}_q\boldsymbol{\Sigma}_1\mathbf{V}_1^{T}
		\end{bmatrix}
		=
		\begin{bmatrix}
			0\\
			\boldsymbol{\Sigma}_2\mathbf{V}_2^{T}
			-
			\mathbf{F}_q
			\boldsymbol{\Sigma}_1\mathbf{V}_1^{T}
		\end{bmatrix}.
	\end{equation}
	
	Since $\mathbf{V}_1\in\mathbb{R}^{n\times k}$ and $\mathbf{V}_2\in\mathbb{R}^{n\times(n-k)}$ consist of the first $k$ and the remaining right singular vectors respectively, they satisfy $\mathbf{V}_1^{T}\mathbf{V}_2=0$. Thus, the two terms are orthogonal under the Frobenius inner product, yielding
	\begin{align}
		\|
		\mathbf{A}'-\mathbf{Z}_q\mathbf{X}
		\|_F^2=
		\|\boldsymbol{\Sigma}_2\|_F^2
		+
		\|\mathbf{F}_q\boldsymbol{\Sigma}_1
		\|_F^2=
		\|\boldsymbol{\Sigma}_2\|_F^2
		+
		\left\|
		\boldsymbol{\Sigma}_2^{2q+1}
		\boldsymbol{\Omega}_2
		\boldsymbol{\Omega}_1^{\dagger}
		\boldsymbol{\Sigma}_1^{-2q}
		\right\|_F^2 .
	\end{align}
	
	Finally, let $\mathbf{Q}$ be the orthonormal basis matrix of $\mathbf{Y}$, for instance, the $\mathbf{Q}$ factor from the QR decomposition of $\mathbf{Y}$, so that $\operatorname{range}(\mathbf{Q}) = \operatorname{range}(\mathbf{Y})$. Since $\mathbf{U}$ is an orthogonal matrix and the Frobenius norm is invariant under orthogonal transformations, transforming the above inequality from the $\mathbf{A}'$ coordinate system back to the original coordinate system yields \eqref{eq:power_range_determination}.
\end{proof}

\subsection{The Proof of Theorem 4.2}
\begin{proof}
	
	Let $\mathbf Q\in\mathbb R^{m\times\ell}$ have orthonormal
	columns, so that $\mathbf Q^T\mathbf Q=\mathbf I_\ell$ and
	$\operatorname{range}(\mathbf Q)=\operatorname{range}(\mathbf Y)$.
	We define
	\[
	\mathbf B=\mathbf Q^T\mathbf A\in\mathbb R^{\ell\times n},
	\]
	and let $\mathbf B_k$ be a best rank-at-most-$k$ approximation
	to $\mathbf B$ in the Frobenius norm, obtained from its truncated
	SVD. The practical randomized SVD approximation is
	\[
	\widetilde{\mathbf A}_k=\mathbf Q\mathbf B_k.
	\]
	Let $\mathbf A_k$ denote a best rank-at-most-$k$ approximation
	to $\mathbf A$ in the Frobenius norm.
	
	Since $\mathbf Q\mathbf Q^T$ is the orthogonal projector onto
	$\operatorname{range}(\mathbf Q)$, we decompose the error as
	\[
	\begin{aligned}
		\mathbf A-\widetilde{\mathbf A}_k
		&=
		(\mathbf I-\mathbf Q\mathbf Q^T)\mathbf A
		+\mathbf Q(\mathbf B-\mathbf B_k).
	\end{aligned}
	\]
	The columns of $(\mathbf I-\mathbf Q\mathbf Q^T)\mathbf A$
	belong to $\operatorname{range}(\mathbf Q)^\perp$, whereas the
	columns of $\mathbf Q(\mathbf B-\mathbf B_k)$ belong to
	$\operatorname{range}(\mathbf Q)$. Thus the two terms are
	orthogonal in the Frobenius inner product, and
	\[
	\|\mathbf A-\widetilde{\mathbf A}_k\|_F^2
	=
	\|(\mathbf I-\mathbf Q\mathbf Q^T)\mathbf A\|_F^2
	+\|\mathbf Q(\mathbf B-\mathbf B_k)\|_F^2.
	\]
	Because $\mathbf Q^T\mathbf Q=\mathbf I_\ell$,
	\[
	\|\mathbf Q(\mathbf B-\mathbf B_k)\|_F
	=\|\mathbf B-\mathbf B_k\|_F.
	\]
	Moreover, $\mathbf Q^T\mathbf A_k$ has rank at most $k$.
	By the optimality of $\mathbf B_k$ as a best rank-at-most-$k$
	approximation to $\mathbf B$,
	\[
	\begin{aligned}
		\|\mathbf B-\mathbf B_k\|_F
		\leq \|\mathbf B-\mathbf Q^T\mathbf A_k\|_F
		=\|\mathbf Q^T(\mathbf A-\mathbf A_k)\|_F
		\leq \|\mathbf A-\mathbf A_k\|_F.
	\end{aligned}
	\]
	The final inequality follows because multiplication by
	$\mathbf Q^T$ is a contraction in the Frobenius norm. Hence
	\[
	\|\mathbf Q(\mathbf B-\mathbf B_k)\|_F^2
	\leq \|\mathbf A-\mathbf A_k\|_F^2
	=\|\boldsymbol{\Sigma}_2\|_F^2.
	\]
	Combining this estimate with the bound for
	$\|(\mathbf I-\mathbf Q\mathbf Q^T)\mathbf A\|_F^2$
	established above proves \eqref{eq:power_range_det}.
\end{proof}

\subsection{Expectation and High-Probability Bounds for Randomized SVD}
\label{app:dimension_free_bounds}
The bound in Theorem~\ref{thm:rsvd_high_prob_frob} contains an explicit
factor involving \(\sqrt{n-k}\), which may make it conservative for
large matrices. To avoid this factor, we estimate the expected squared
Frobenius norm of the random residual directly, rather than bounding
the spectral norm of \(\boldsymbol{\Omega}_2\).
For a standard Gaussian test matrix and \(p>1\), this yields an
expectation bound and, through Markov's inequality, a probability bound.
Both bounds retain \(\rho_k^{4q}\), thereby showing how power iterations
improve the estimates when \(\rho_k<1\).
\begin{corollary}
	\label{cor:rsvd_expected_frob}
	Assume that \(p>1\). Under the assumptions of
	Theorem~\ref{thm:rsvd_high_prob_frob}, the practical randomized SVD
	approximation satisfies
	\begin{equation}
		\mathbb{E}
		\left\|
		\mathbf{A}-\widetilde{\mathbf{A}}_k
		\right\|_F^2
		\leq
		\left(
		2+\frac{k}{p-1}\rho_k^{4q}
		\right)
		\Delta_k(\mathbf{A})^2 .
		\label{eq:rsvd_expected_frob}
	\end{equation}
\end{corollary}

\begin{proof}
	By \eqref{eq:step1} and the first inequality in \eqref{eq:step2},
	\begin{equation}
		\begin{aligned}
			\mathbb{E}
			\left\|
			\mathbf{A}-\widetilde{\mathbf{A}}_k
			\right\|_F^2
			&\leq
			2\Delta_k(\mathbf A)^2
			+
			\rho_k^{4q}
			\mathbb{E}
			\left\|
			\boldsymbol{\Sigma}_2
			\boldsymbol{\Omega}_2
			\boldsymbol{\Omega}_1^\dagger
			\right\|_F^2 .
		\end{aligned}
	\end{equation}
	
	Conditioning on \(\boldsymbol{\Omega}_1\) and using the independence of
	\(\boldsymbol{\Omega}_1\) and \(\boldsymbol{\Omega}_2\), we obtain
	\begin{equation}
		\mathbb{E}_{\boldsymbol{\Omega}_2}
		\left[
		\left\|
		\boldsymbol{\Sigma}_2
		\boldsymbol{\Omega}_2
		\boldsymbol{\Omega}_1^\dagger
		\right\|_F^2
		\,\middle|\,
		\boldsymbol{\Omega}_1
		\right]
		=
		\|\boldsymbol{\Sigma}_2\|_F^2
		\|\boldsymbol{\Omega}_1^\dagger\|_F^2 .
	\end{equation}
	
	Since
	$\boldsymbol{\Omega}_1\boldsymbol{\Omega}_1^T$
	has a Wishart distribution, the standard inverse-Wishart moment
	formula gives
	\[
	\mathbb{E}
	\operatorname{tr}
	\left[
	(\boldsymbol{\Omega}_1\boldsymbol{\Omega}_1^T)^{-1}
	\right]
	=
	\frac{k}{p-1};
	\]
	see~\cite{GuptaNagar2000}.
	Substitution into the preceding inequality proves
	\eqref{eq:rsvd_expected_frob}.
\end{proof}

\begin{corollary}
	\label{cor:rsvd_dimension_independent}
	Assume that \(p>1\). For any \(\delta\in(0,1)\), under the assumptions of
	Theorem~\ref{thm:rsvd_high_prob_frob}, with probability at least
	\(1-\delta\),
	\begin{equation}
		\left\|
		\mathbf{A}-\widetilde{\mathbf{A}}_k
		\right\|_F^2
		\leq
		\left(
		2+
		\frac{k}{(p-1)\delta}\rho_k^{4q}
		\right)
		\Delta_k(\mathbf A)^2 .
		\label{eq:rsvd_dimension_independent}
	\end{equation}
\end{corollary}

\begin{proof}
	Let
	\[
	R=
	\left\|
	\boldsymbol{\Sigma}_2^{2q+1}
	\boldsymbol{\Omega}_2
	\boldsymbol{\Omega}_1^\dagger
	\boldsymbol{\Sigma}_1^{-2q}
	\right\|_F^2 .
	\]
	By the proof of Corollary~\ref{cor:rsvd_expected_frob},
	\[
	\mathbb E R
	\leq
	\frac{k}{p-1}\rho_k^{4q}
	\Delta_k(\mathbf A)^2 .
	\]
	Markov's inequality gives
	\[
	\mathbb P\left\{
	R>
	\frac{k}{(p-1)\delta}\rho_k^{4q}
	\Delta_k(\mathbf A)^2
	\right\}
	\leq \delta .
	\]
	Combining this result with \eqref{eq:step1} proves
	\eqref{eq:rsvd_dimension_independent}.
\end{proof}

\section{Local-Matrix Error Analysis of Deterministic and Randomized T3-SVD}
\label{app:local_matrix_error}

Both deterministic and randomized T3-SVD perform a sequence of
Tucker and TT truncations on local intermediate matrices. At step
\(i\), the Tucker truncation acts on a matrix \(\mathbf A_i\), and,
for \(i<N\), the subsequent TT truncation acts on a matrix
\(\mathbf B_i\). These local matrices are formed from tensor
matricizations or unfoldings by applying the previously retained
orthonormal factors and reindexing the entries. Thus, their dimensions
and singular-value distributions may change from step to step.

For deterministic T3-SVD, each local truncation is an orthogonal projection onto the subspace retained by the truncated SVD. After lifting the local residuals to the original tensor space, the discarded residual at each step is orthogonal to the retained subspace containing all subsequent approximations. Since reshaping preserves the Frobenius norm and reconstruction through orthonormal factors is isometric, repeated application of the Pythagorean identity yields an exact decomposition of the squared global error into the sum of the squared local truncation errors. For truncated SVD, these local errors equal the singular-value tails of the actual intermediate matrices processed at the Tucker and TT steps, as established in Theorem~\ref{thm:T3-SVD-frobenius-error-corrected}.

For randomized T3-SVD, the same orthogonal error propagation applies,
but each local truncation is computed by randomized SVD. The local
matrix at step \(s\) depends on the preceding randomized steps.
Conditioned on the information \(\mathcal F_{s-1}\) generated before
that step, the local matrix is fixed. If a fresh Gaussian test matrix,
independent of the preceding random draws, is used at each step, the
single-matrix probability bound can therefore be applied conditionally.
A union bound over the \(L=2N-1\) randomized SVD calls then yields the
global probability bound in Theorem~\ref{thm:t3_rsvd_local}. In
particular, the squared global error propagates as
\[
\|\mathcal T-\widetilde{\mathcal T}\|_F^2
=
\sum_{s=1}^{L} e_s^2,
\qquad L=2N-1,
\]
where \(e_s\) is the discarded residual at local step \(s\).

This local view also motivates the hybrid fallback criteria in
Section~\ref{subsec:hybrid_fallback}. When a local matrix is small or
its target rank is close to its effective dimension, randomized SVD
may offer little computational benefit, so deterministic truncated
SVD can be preferable.

\begin{theorem}[Frobenius error of deterministic T3-SVD]
	\label{thm:T3-SVD-frobenius-error-corrected}
	Let \(\widetilde{\mathcal T}\) be the approximation produced by
	Algorithm~\ref{alg:det_t3} in exact arithmetic, with feasible
	Tucker ranks \(\mu_i\) and TT ranks \(\tau_i\), where
	\(\tau_0=\tau_N=1\).
	We assume that \(\mathbf A_i\) and \(\mathbf B_i\) denote the actual local
	matrices processed at the Tucker and TT steps, respectively.
	We define
	\[
	a_i^2=\sum_{j>\mu_i}\sigma_j(\mathbf A_i)^2,
	\qquad i=1,\ldots,N,
	\]
	and
	\[
	b_i^2=\sum_{j>\tau_i}\sigma_j(\mathbf B_i)^2,
	\qquad i=1,\ldots,N-1.
	\]
	Then
	\begin{equation}
		\|\mathcal T-\widetilde{\mathcal T}\|_F^2
		=
		\sum_{i=1}^{N}a_i^2
		+
		\sum_{i=1}^{N-1}b_i^2.
		\label{eq:det_t3_local_error_identity}
	\end{equation}
\end{theorem}

\begin{proof}
	At the \(i\)-th Tucker step, the truncated SVD gives
	\[
	\mathbf A_i
	=
	\mathbf U_i\mathbf C_i+\mathbf E_i^{\mathrm{Tucker}},
	\qquad
	\mathbf C_i=\mathbf U_i^T\mathbf A_i,
	\]
	where
	\[
	\mathbf U_i^T\mathbf U_i=\mathbf I_{\mu_i},
	\qquad
	\mathbf U_i^T\mathbf E_i^{\mathrm{Tucker}}=\mathbf 0,
	\qquad
	\|\mathbf E_i^{\mathrm {Tucker}}\|_F^2=a_i^2.
	\]
	Consequently,
	\begin{equation}
		\|\mathbf A_i\|_F^2
		=
		a_i^2+\|\mathbf C_i\|_F^2.
		\label{eq:det_t3_tucker_pythagoras}
	\end{equation}
	
	For \(i<N\), the matrix \(\mathbf B_i\) is obtained by
	reindexing \(\mathbf C_i\), and its truncated SVD gives
	\[
	\mathbf B_i
	=
	\mathbf W_i\mathbf D_i+\mathbf E_i^{\mathrm{TT}},
	\qquad
	\mathbf D_i=\mathbf W_i^T\mathbf B_i,
	\]
	with
	\[
	\mathbf W_i^T\mathbf W_i=\mathbf I_{\tau_i},
	\qquad
	\mathbf W_i^T\mathbf E_i^{\mathrm{TT}}=\mathbf 0,
	\qquad
	\|\mathbf E_i^{\mathrm{TT}}\|_F^2=b_i^2.
	\]
	Thus,
	\begin{equation}
		\|\mathbf B_i\|_F^2
		=
		b_i^2+\|\mathbf D_i\|_F^2.
		\label{eq:det_t3_tt_pythagoras}
	\end{equation}
	
	Every reindexing in the algorithm preserves the Frobenius norm.
	Furthermore, reconstruction through a retained orthonormal
	factor is an isometry. The discarded residual at each step is
	orthogonal to the retained subspace containing all subsequent
	approximations. Therefore, repeated application of the
	Pythagorean identity gives
	\[
	\|\mathcal T-\widetilde{\mathcal T}\|_F^2
	=
	\sum_{i=1}^{N}\|\mathbf E_i^{\mathrm {Tucker}}\|_F^2
	+
	\sum_{i=1}^{N-1}\|\mathbf E_i^{\mathrm{TT}}\|_F^2,
	\]
	which proves \eqref{eq:det_t3_local_error_identity}.
\end{proof}

\begin{theorem}[Error bound for randomized T3-SVD]
	\label{thm:t3_rsvd_local}
	Let \(p\geq2\) and let \(q\geq0\) be an integer.
	Index the local SVD calls in their execution order by
	\(s=1,\ldots,L\), where \(L=2N-1\).
	Assume that \(\mathbf M_s\) denotes the input matrix at step \(s\), and let
	\(k_s\) denote its target rank. Specifically,
	\[
	\mathbf M_{2i-1}=\mathbf A_i,
	\qquad k_{2i-1}=\mu_i,
	\qquad i=1,\ldots,N,
	\]
	and
	\[
	\mathbf M_{2i}=\mathbf B_i,
	\qquad k_{2i}=\tau_i,
	\qquad i=1,\ldots,N-1.
	\]
	For each randomized step, we assume that
	\[
	k_s+p\leq\min\{\operatorname{rows}(\mathbf M_s),
	\operatorname{cols}(\mathbf M_s)\},
	\qquad
	\sigma_{k_s}(\mathbf M_s)>0.
	\]
	We define the local truncation error and spectral-gap ratio by
	\[
	d_s^2=\sum_{j>k_s}\sigma_j(\mathbf M_s)^2,
	\qquad
	\rho_s=
	\frac{\sigma_{k_s+1}(\mathbf M_s)}
	{\sigma_{k_s}(\mathbf M_s)}.
	\]
	Assume that each randomized step uses a fresh standard Gaussian
	test matrix, independent of all preceding random draws.
	
	For any deterministic failure budgets
	\(\delta_s\in(0,1)\), the output satisfies
	\begin{equation}
		\|\mathcal T-\widetilde{\mathcal T}\|_F^2
		\leq
		\sum_{s=1}^{L}
		\left(
		2+\frac{k_s}{(p-1)\delta_s}\rho_s^{4q}
		\right)d_s^2
		\label{eq:t3_local_probability}
	\end{equation}
	with probability at least
	\(1-\sum_{s=1}^{L}\delta_s\).
	
	In particular, choosing \(\delta_s=\delta/L\) gives
	\begin{equation}
		\|\mathcal T-\widetilde{\mathcal T}\|_F^2
		\leq
		\sum_{s=1}^{L}
		\left(
		2+\frac{Lk_s}{(p-1)\delta}\rho_s^{4q}
		\right)d_s^2
		\label{eq:t3_uniform_probability}
	\end{equation}
	with probability at least \(1-\delta\).
\end{theorem}

\begin{proof}
	We let \(\mathbf Q_s\) is the matrix of retained orthonormal left
	singular vectors at step \(s\), and define
	\[
	e_s=
	\|(\mathbf I-\mathbf Q_s\mathbf Q_s^T)\mathbf M_s\|_F.
	\]
	In exact arithmetic, the retained coefficient matrix is
	\(\mathbf Q_s^T\mathbf M_s\).
	For randomized SVD, this identity follows from the truncated SVD
	of the projected matrix.
	
	Reshaping preserves the Frobenius norm, and multiplication by
	the retained orthonormal factors defines an isometric embedding.
	At each step, the discarded residual is orthogonal to the
	retained subspace containing all subsequent approximations.
	Repeated application of the Pythagorean identity therefore yields
	\begin{equation}
		\|\mathcal T-\widetilde{\mathcal T}\|_F^2
		=
		\sum_{s=1}^{L}e_s^2.
		\label{eq:t3_orthogonal_errors}
	\end{equation}
	
	Let \(\mathcal F_{s-1}\) denote the information generated before
	step \(s\). Conditional on \(\mathcal F_{s-1}\), the input matrix
	\(\mathbf M_s\) is fixed, whereas the current Gaussian test
	matrix is independent of \(\mathcal F_{s-1}\).
	Applying Corollary~\ref{cor:rsvd_dimension_independent}
	conditionally gives
	\[
	\mathbb P\left\{
	e_s^2>
	\left(
	2+\frac{k_s}{(p-1)\delta_s}\rho_s^{4q}
	\right)d_s^2
	\,\middle|\,
	\mathcal F_{s-1}
	\right\}
	\leq\delta_s.
	\]
	Taking expectations shows that the unconditional failure
	probability at step \(s\) is also at most \(\delta_s\).
	A union bound, together with
	\eqref{eq:t3_orthogonal_errors}, proves
	\eqref{eq:t3_local_probability}.
	The uniform-budget result follows by setting
	\(\delta_s=\delta/L\).
\end{proof}

\begin{remark}
	The bound contains no explicit factor involving the dimensions of
	the local matrices. Their spectral properties remain represented
	by \(d_s\) and \(\rho_s\).
	
	For a prescribed \(\varepsilon>0\), if
	\begin{equation}
		\frac{k_s}{(p-1)\delta_s}\rho_s^{4q}
		\leq\varepsilon
		\qquad\text{for every }s,
		\label{eq:t3_gap_condition}
	\end{equation}
	then, on the simultaneous success event,
	\[
	\|\mathcal T-\widetilde{\mathcal T}\|_F
	\leq
	\sqrt{2+\varepsilon}
	\left(\sum_{s=1}^{L}d_s^2\right)^{1/2}.
	\]
	When \(0<\rho_s<1\), condition
	\eqref{eq:t3_gap_condition} is ensured by
	\[
	q\geq
	\max\left\{
	0,\,
	\left\lceil
	\frac{
		\log\!\left(k_s/((p-1)\delta_s\varepsilon)\right)
	}{
		4\log(1/\rho_s)
	}
	\right\rceil
	\right\}.
	\]
	Thus, a smaller local spectral-gap ratio permits fewer power
	iterations. If \(\rho_s=1\), increasing \(q\) does not improve
	this bound.
	
	The quantities \(d_s\) and \(\rho_s\) depend on the preceding
	randomized steps. Consequently, this condition provides a
	diagnostic based on the realized local matrices; an a priori
	choice of \(q\) requires suitable bounds on their spectra.
\end{remark}

For a step computed by deterministic truncated SVD, its contribution
is exactly \(d_s^2\), and no failure budget is required.
The preceding analysis assumes exact arithmetic and positive
target singular values at randomized steps. It does not provide
a finite-precision stability guarantee when
\(\sigma_{k_s}(\mathbf M_s)\) is close to zero.
In implementation, power iterations should use intermediate
orthogonalization, and numerically rank-deficient cases should
be handled by an appropriate rank-revealing procedure.

\section{Algorithm Variants and Baseline Selection}
\label{app:variants}

The sequential Tucker--TT framework first applies a Tucker decomposition and then performs a TT decomposition on the resulting core tensor. It admits four combinations of deterministic and randomized SVD at the two stages, as summarized in Table~\ref{tab:algorithm_variants}. The alternating T3-SVD and T3-rSVD procedures studied in the main article interleave Tucker and TT truncations.

In Section~\ref{sec:comparison_tt_tucker}, A1 serves as the sequential Tucker--TT baseline. The supplementary experiment below compares A1--A4 to examine how randomizing each stage affects runtime and approximation accuracy within the sequential framework.

\begin{table}[htbp]
	\centering
	\caption{Four variants of the sequential Tucker--TT framework.}
	\label{tab:algorithm_variants}
	\begin{tabular}{llll}
		\hline
		Variant & Tucker stage & TT stage & Role in this work \\
		\hline
		A1 & Deterministic SVD & Deterministic SVD & Sequential baseline \\
		A2 & Randomized SVD    & Deterministic SVD & Mixed variant \\
		A3 & Deterministic SVD & Randomized SVD    & Mixed variant \\
		A4 & Randomized SVD    & Randomized SVD    & Fully randomized \\
		\hline
	\end{tabular}
\end{table}

We use the fifth-order smooth tensor $\mathcal{A}$ of Example \ref{ex:smoooth_tensor} of the main article and vary the common mode size over $I=10,15,\ldots,45$. The target rank is $8$ in each Tucker mode and $5$ at each internal TT bond for all four variants. Every randomized SVD uses $(p,q)=(5,0)$. Each configuration is run three times. We report the median elapsed time for decomposition and reconstruction and the mean relative Frobenius reconstruction error.

\begin{figure}[htbp]
	\centering
	\includegraphics[width=0.98\textwidth]{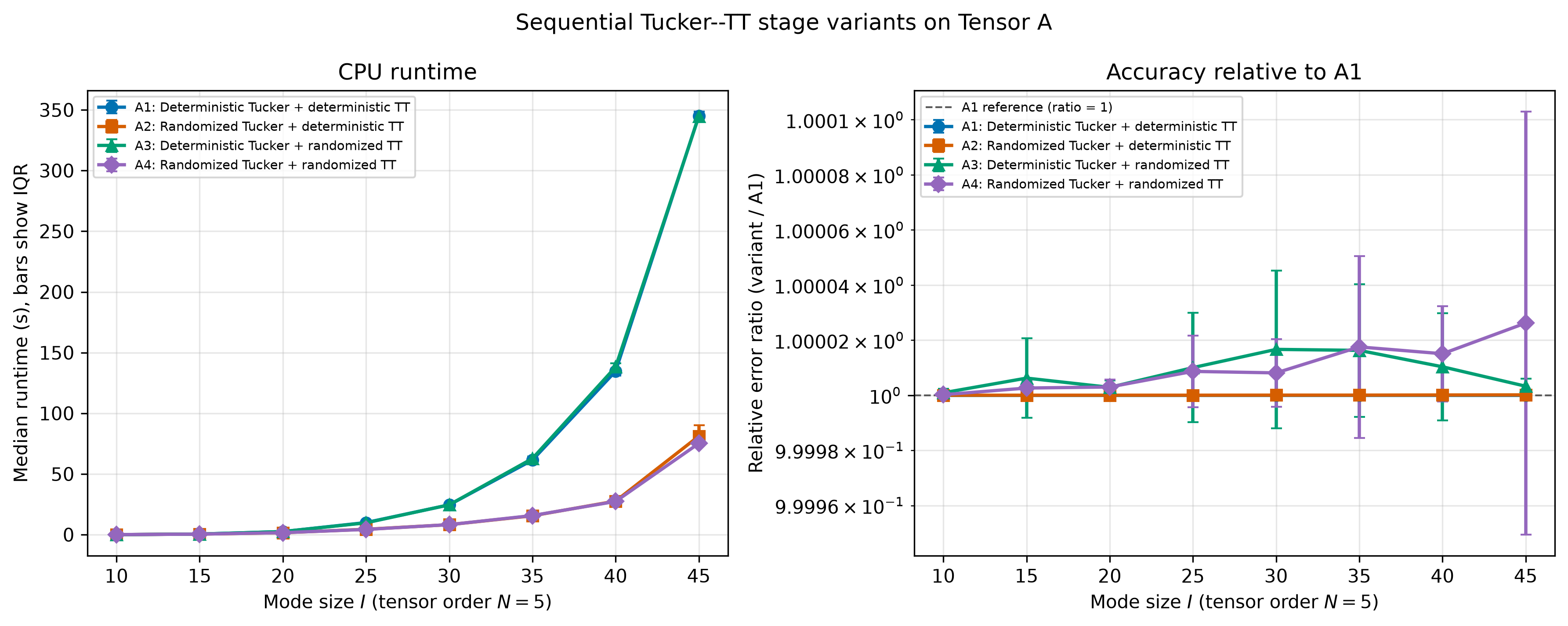}
	\caption{Performance of the four sequential Tucker--TT variants on
		Tensor~$\mathcal{A}$ as the common mode size $I$ increases, with tensor
		order fixed at $N=5$. The left panel shows median elapsed time for
		decomposition and reconstruction, with error bars indicating the
		interquartile range. The right panel shows the mean relative
		Frobenius error ratio with respect to A1 on a logarithmic scale.
		Error bars indicate one sample standard deviation over ten runs.}
	\label{fig:tucker_tt_stage_variants_a}
\end{figure}

Figure~\ref{fig:tucker_tt_stage_variants_a} shows that randomizing the Tucker stage provides the main runtime reduction at larger mode sizes. At $I=45$, A2 and A4 achieve speedups of approximately $4.25\times$ and $4.59\times$, respectively, over A1. In contrast, A3, which randomizes
only the TT stage, has nearly the same median runtime as A1. The timing interquartile ranges of A2 and A4 overlap at $I=45$, so their median runtime difference does not establish a clear advantage from also randomizing the TT stage. This pattern is consistent with the Tucker stage factoring unfoldings of the original tensor, whose dimensions grow with $I$, while the TT stage operates on a core of fixed size
$8\times8\times8\times8\times8$.

The right panel shows the relative error ratio with A1 as the reference. Across all tested mode sizes, the four variants have nearly identical mean relative Frobenius errors. At $I=45$, all errors are approximately $2.69\times10^{-5}$, and the largest mean error ratio among A2--A4 is about $1.00003$. Thus, for this tensor and the selected ranks, randomizing the Tucker stage substantially reduces runtime while preserving the approximation accuracy of the deterministic sequential baseline. Randomizing the TT stage alone provides little runtime benefit in this experiment.

\section{Supplementary Numerical Results}
\label{app:supplementary_results}

This appendix provides the detailed numerical data corresponding to the baseline comparison in Section~\ref{sec:comparison_tt_tucker}, as well as additional experiments investigating the influence of different random test matrices. The baselines reported in Tables~\ref{tab:tensor_a_data} and~\ref{tab:tensor_b_data} are the deterministic T3-SVD, the TT-SVD, the randomized TT-SVD (randTT-SVD)~\cite{huber_randomized_2017}, the PSTT method~\cite{shi_parallel_2023}, and the sequential Tucker--TT approach, matching the methods introduced in Section~\ref{sec:comparison_tt_tucker}.

\subsection{Detailed Accuracy and Efficiency Data}
\label{app:tables}
Tables~\ref{tab:tensor_a_data} and~\ref{tab:tensor_b_data} report the exact median CPU times and relative Frobenius errors for Tensor \(\mathcal{A}\) and Tensor \(\mathcal{B}\), respectively. These results correspond to the comparative experiments illustrated in Figures~\ref{fig:tensor_a_comparison} and~\ref{fig:tensor_b_comparison}. As the exact values indicate, the T3-based methods consistently provide lower errors under a matched parameter budget, while T3-rSVD achieves significant speedups without sacrificing accuracy.

\begin{table}[htbp]
	\centering
	\caption{
		Median CPU time and relative Frobenius error for Tensor \(\mathcal{A}\) under different mode size \(I\) with \(I_1=\cdots=I_N=I\).
	}
	\label{tab:tensor_a_data}
	\resizebox{\textwidth}{!}{
		\begin{tabular}{l|cc|cc|cc|cc}
			\hline
			\multirow{2}{*}{Method} & \multicolumn{2}{c|}{\(I=10\)} & \multicolumn{2}{c|}{\(I=20\)} & \multicolumn{2}{c|}{\(I=30\)} & \multicolumn{2}{c}{\(I=40\)} \\
			& Time (s) & Rel. Error & Time (s) & Rel. Error & Time (s) & Rel. Error & Time (s) & Rel. Error \\
			\hline
			detT3-SVD & 0.0281 & \(4.553\times 10^{-7}\) & 2.08 & \(1.371\times 10^{-6}\) & 16.6 & \(1.585\times 10^{-6}\) & 80.6 & \(1.383\times 10^{-6}\) \\
			T3-rSVD (5,0) & 0.0278 & \(4.553\times 10^{-7}\) & 1.24 & \(1.371\times 10^{-6}\) & 6.36 & \(1.585\times 10^{-6}\) & 24.9 & \(1.383\times 10^{-6}\) \\
			T3-rSVD (10,1) & 0.0232 & \(4.553\times 10^{-7}\) & 1.9 & \(1.371\times 10^{-6}\) & 10 & \(1.585\times 10^{-6}\) & 44.7 & \(1.383\times 10^{-6}\) \\
			TT-SVD & 0.0187 & \(4.485\times 10^{-7}\) & 2.58 & \(1.485\times 10^{-5}\) & 13.8 & \(3.058\times 10^{-5}\) & 57.4 & \(2.774\times 10^{-5}\) \\
			randTT-SVD (10,1) & 0.0476 & \(4.485\times 10^{-7}\) & 1.06 & \(1.485\times 10^{-5}\) & 4.83 & \(3.058\times 10^{-5}\) & 22.4 & \(2.774\times 10^{-5}\) \\
			PSTT (10,1) & 0.0754 & \(4.501\times 10^{-7}\) & 1.78 & \(1.700\times 10^{-5}\) & 9.74 & \(3.359\times 10^{-5}\) & 50.9 & \(3.157\times 10^{-5}\) \\
			Tucker-TT & 0.0467 & \(4.553\times 10^{-7}\) & 4.94 & \(1.374\times 10^{-6}\) & 47.4 & \(1.592\times 10^{-6}\) & 303 & \(1.402\times 10^{-6}\) \\
			\hline
		\end{tabular}
	}
\end{table}

\begin{table}[htbp]
	\centering
	\caption{
		Median CPU time and relative Frobenius error for Tensor \(\mathcal{B}\) under different mode size \(I\) with \(I_1=\cdots=I_N=I\).
	}
	\label{tab:tensor_b_data}
	\resizebox{\textwidth}{!}{
		\begin{tabular}{l|cc|cc|cc|cc}
			\hline
			\multirow{2}{*}{Method} & \multicolumn{2}{c|}{\(I=10\)} & \multicolumn{2}{c|}{\(I=20\)} & \multicolumn{2}{c|}{\(I=30\)} & \multicolumn{2}{c}{\(I=40\)} \\
			& Time (s) & Rel. Error & Time (s) & Rel. Error & Time (s) & Rel. Error & Time (s) & Rel. Error \\
			\hline
			detT3-SVD & 0.0517 & \(3.296\times 10^{-13}\) & 2.02 & \(1.663\times 10^{-12}\) & 16.5 & \(2.774\times 10^{-12}\) & 81.9 & \(4.750\times 10^{-12}\) \\
			T3-rSVD (5,0) & 0.0728 & \(3.297\times 10^{-13}\) & 1.34 & \(1.604\times 10^{-12}\) & 6.3 & \(2.464\times 10^{-12}\) & 27.9 & \(2.992\times 10^{-12}\) \\
			T3-rSVD (10,1) & 0.0646 & \(3.296\times 10^{-13}\) & 1.91 & \(1.663\times 10^{-12}\) & 9.98 & \(2.464\times 10^{-12}\) & 45.7 & \(2.990\times 10^{-12}\) \\
			TT-SVD & 0.0228 & \(3.292\times 10^{-13}\) & 2.04 & \(1.298\times 10^{-9}\) & 13.7 & \(4.524\times 10^{-8}\) & 63.1 & \(5.003\times 10^{-8}\) \\
			randTT-SVD (10,1) & 0.0444 & \(3.287\times 10^{-13}\) & 1.03 & \(1.298\times 10^{-9}\) & 4.89 & \(4.524\times 10^{-8}\) & 21.7 & \(5.003\times 10^{-8}\) \\
			PSTT (10,1) & 0.0718 & \(3.289\times 10^{-13}\) & 1.94 & \(1.298\times 10^{-9}\) & 9.88 & \(4.534\times 10^{-8}\) & 38.3 & \(5.023\times 10^{-8}\) \\
			Tucker-TT & 0.0473 & \(3.288\times 10^{-13}\) & 4.81 & \(1.788\times 10^{-12}\) & 47.5 & \(3.456\times 10^{-12}\) & 283 & \(5.654\times 10^{-12}\) \\
			\hline
		\end{tabular}
	}
\end{table}

\subsection{Influence of Random Test Matrices}
\label{app:random_matrices}

We examine the sensitivity of T3-rSVD to the choice of random test
matrix by comparing four variants: Gaussian, Uniform, Khatri--Rao
Gaussian (KR-Gaussian), and Khatri--Rao Uniform (KR-Uniform).
The KR variants are constructed as column-wise Kronecker products
of independent random factor matrices. Here, ``Gaussian'' and
``Uniform'' refer to the distributions of the factor entries;
the resulting KR matrices generally have dependent entries,
and KR-Gaussian entries are not generally Gaussian.

All experiments use the same noise-free tensor
$\mathcal{T}\in\mathbb{R}^{100\times100\times100\times100}$,
constructed from a Gaussian core of size
$10\times10\times10\times10$ and four independently generated
orthonormal factor matrices, using random seed 2026.
For the TT-rank sweep, the target Tucker ranks are fixed at
$(10,10,10,10)$, while the internal TT-rank requests are
$(2,4,2)$, $(4,16,4)$, $(6,36,6)$, $(8,64,8)$, and $(10,100,10)$.
For the Tucker-rank sweep, the target Tucker ranks are
$(n,n,n,n)$ with $n\in\{2,4,6,8,10\}$, while the TT-rank request
is fixed at $(10,100,10)$; each requested rank is clipped to the
available dimensions of the corresponding intermediate matrix.

\begin{figure}[htbp]
	\centering
	\includegraphics[width=0.98\textwidth]{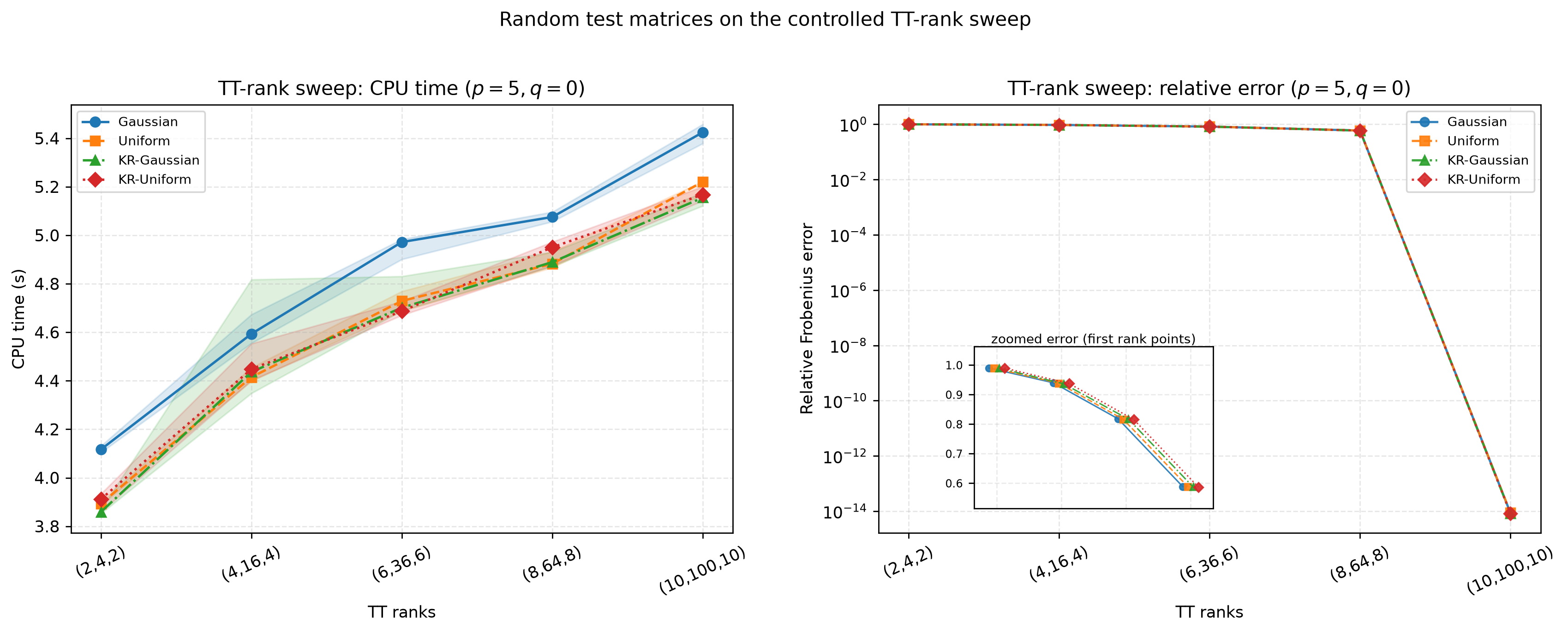}
	\caption{
		Influence of random test matrices on the TT-rank sweep
		of T3-rSVD with $p=5$ and $q=0$.
		The target Tucker ranks are fixed at $(10,10,10,10)$.
		Left: median elapsed time, with shaded bands indicating
		the 25th--75th percentiles over seven repetitions.
		Right: median relative Frobenius error; the inset
		enlarges the first four rank configurations.
	}
	\label{fig:app_tt_rank_matrix}
\end{figure}

\begin{figure}[htbp]
	\centering
	\includegraphics[width=0.98\textwidth]{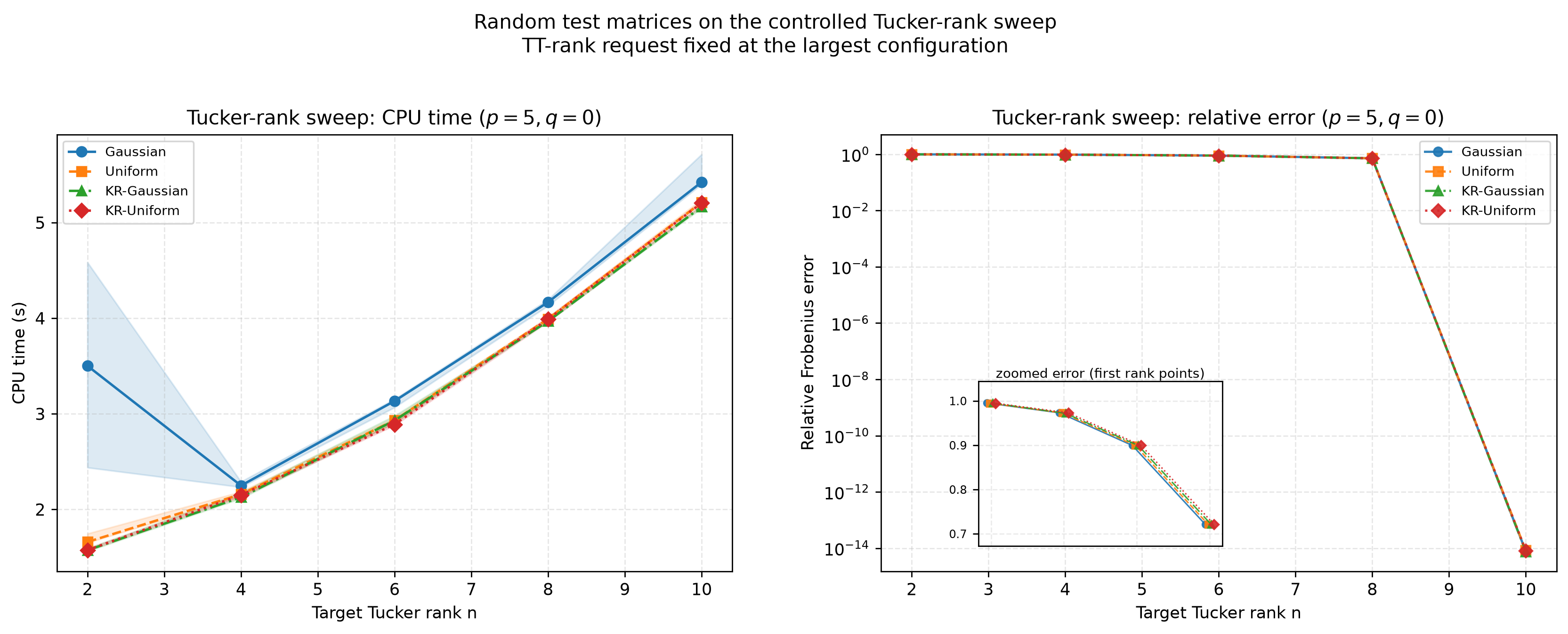}
	\caption{
		Influence of random test matrices on the Tucker-rank
		sweep of T3-rSVD with $p=5$ and $q=0$.
		The target Tucker ranks are $(n,n,n,n)$,
		$n\in\{2,4,6,8,10\}$, and the TT-rank request is fixed
		at $(10,100,10)$, subject to intermediate matrix dimensions.
		Left: median elapsed time, with shaded bands indicating
		the 25th--75th percentiles over seven repetitions.
		Right: median relative Frobenius error; the inset
		enlarges the first four rank configurations.
	}
	\label{fig:app_tucker_rank_matrix}
\end{figure}

Figures~\ref{fig:app_tt_rank_matrix}
and~\ref{fig:app_tucker_rank_matrix} report results with
oversampling $p=5$ and no power iterations ($q=0$).
Each configuration is repeated seven times. All four variants
use the same input tensor, rank requests, algorithmic parameters,
and repetition count. At each fixed rank configuration, the random
generator is initialized with the same seed across matrix types
for each repetition, with successive repetition seeds differing
by 1009. Thus, the variants share the same seed schedule and
experimental budget, although their generated test matrices differ.
Deterministic SVD fallback is disabled so that the specified
test-matrix construction is used at every randomized SVD step.

For an intermediate matrix $\mathbf A\in\mathbb{R}^{a\times b}$ with
effective target rank $k$, the test matrix has size
$b\times\ell$, where $\ell=\min(k+p,a,b)$.
The four constructions are:
\begin{itemize}
	\item \textit{Gaussian matrix}: the entries of
	$\Omega\in\mathbb{R}^{b\times\ell}$ are independent samples
	from $\mathcal{N}(0,1)$.
	
	\item \textit{Uniform matrix}: the entries of $\mathbf \Omega$ are
	independent samples from $\mathcal{U}(-1,1)$, with zero mean
	and variance $1/3$, matching the implementation.
	
	\item \textit{KR-Gaussian matrix}: the test matrix is
	constructed as
	\[
	\mathbf \Omega=\mathbf \Omega_1\odot\cdots\odot\mathbf \Omega_s,
	\qquad
	\mathbf \Omega_j\in\mathbb{R}^{m_j\times\ell},
	\qquad
	\prod_{j=1}^{s}m_j=b,
	\]
	where the factors are independently generated with independent
	$\mathcal{N}(0,1)$ entries. Each column of $\mathbf \Omega$ is the
	Kronecker product of the corresponding factor columns.
	
	\item \textit{KR-Uniform matrix}: the same Khatri--Rao
	construction is used, with independent factor entries drawn
	from $\mathcal{U}(-1,1)$.
\end{itemize}

The KR factor dimensions follow the tensor indices combined into
the column index of each unfolding. Specifically, at mode $i$,
the Tucker-stage factor dimensions are $(I_2,\ldots,I_N)$ for
$i=1$ and $(r_{i-1},I_{i+1},\ldots,I_N)$ for $i>1$;
the TT-stage factor dimensions are $(I_{i+1},\ldots,I_N)$.
Here, $N=4$, $I_j=100$, and $r_{i-1}$ denotes the actual preceding
TT rank. The implementation explicitly forms the resulting KR
test matrix before multiplication.

The reported times are median elapsed times over seven repetitions,
measured using \texttt{time.perf\_counter()}, with shaded bands
indicating the 25th--75th percentiles.
Timing includes the complete decomposition call, including
test-matrix generation and sketch multiplication, but excludes
input tensor generation, random-generator initialization,
reconstruction, and error evaluation.
Diagnostic output is redirected to an in-memory buffer during timing.
The reported relative Frobenius errors are the medians of
$\|\mathcal{T}-\widehat{\mathcal{T}}\|_F/\|\mathcal{T}\|_F$.

Figures~\ref{fig:app_tt_rank_matrix}
and~\ref{fig:app_tucker_rank_matrix} compare the runtime and
reconstruction accuracy of the four test-matrix variants.
In the TT-rank sweep, the relative Frobenius errors decrease
as the requested TT ranks increase, while the median runtimes
generally increase. A similar accuracy trend is observed in
the Tucker-rank sweep, although the runtime curves are not
monotone at the smallest ranks. In both experiments, the error
curves of the four variants nearly overlap. The insets reveal
the gradual error reduction over the first four configurations,
whereas the largest rank configuration yields errors close to
machine precision.

The Uniform, KR-Gaussian, and KR-Uniform variants generally
have lower median elapsed times than the Gaussian variant.
The shaded interquartile bands also show variability across
repetitions, particularly for the Gaussian variant at the
smallest Tucker rank. These results suggest that the choice
of test matrix can affect runtime while yielding comparable
reconstruction accuracy in the present experiments.
Since the KR test matrices are explicitly formed, these timing
results do not demonstrate an advantage from implicit
structured multiplication. Nor do the observed similarities
in accuracy establish equivalent theoretical approximation
guarantees for the four distributions.

\bibliographystyle{siamplain}
\bibliography{references}
\end{document}

%% file: ex_shared.tex
\usepackage{amsfonts}
\usepackage{graphicx}
\usepackage{epstopdf}
\newlength{\algorithmicindent}
\usepackage{algorithmicx}
\usepackage{algpseudocode}
\usepackage{amsopn}
\usepackage{microtype}

\ifpdf
\DeclareGraphicsExtensions{.eps,.pdf,.png,.jpg}
\else
\DeclareGraphicsExtensions{.eps}
\fi

\newsiamremark{remark}{Remark}
\newsiamremark{hypothesis}{Hypothesis}
\crefname{hypothesis}{Hypothesis}{Hypotheses}
\newsiamthm{claim}{Claim}
\newsiamremark{example}{Example}
\crefname{example}{Example}{Examples}
\crefname{theorem}{Theorem}{Theorems}

\headers{randomized tucker tensor train decomposition}{Zuojie Yu, Maolin Che, Wensheng Jia}
\title{Randomized Tucker Tensor Train Decompositions Using Singular Value Decomposition for High-Dimensional Tensors\thanks{Submitted to the editors DATE.\funding{This work is supported by the National Natural Science Foundation of China (No. 12561095) and the Special Posts of Guizhou University (No. [2025]06).}}}
\author{Zuojie Yu\thanks{School of Mathematics and Statistics, Guizhou University, Guiyang, Guizhou, China.}
\and
Wensheng Jia\thanks{School of Mathematics and Statistics, Guizhou University, Guiyang, Guizhou, China.}
\and
Maolin Che\thanks{School of Mathematics and Statistics, Guizhou University, Guiyang, Guizhou, China. Corresponding author. Email: \email{mlche@gzu.edu.cn}}}

\makeatletter
\newcommand*{\addFileDependency}[1]{\typeout{(#1)}\@addtofilelist{#1}\IfFileExists{#1}{}{\typeout{No file #1.}}}
\makeatother
\newcommand*{\myexternaldocument}[1]{\externaldocument{#1}\addFileDependency{#1.tex}\addFileDependency{#1.aux}}

%% file: references.bib
@article{Eckart1936,
	author    = {Eckart, C. and Young, G.},
	title     = {The approximation of one matrix by another of lower rank},
	journal   = {Psychometrika},
	volume    = {1},
	number    = {3},
	pages     = {211--218},
	year      = {1936},
	doi       = {10.1007/BF02288936}
}

@article{Tucker1966,
	author    = {Tucker, L. R.},
	title     = {Some mathematical notes on three-mode factor analysis},
	journal   = {Psychometrika},
	volume    = {31},
	number    = {3},
	pages     = {279--311},
	year      = {1966},
	doi       = {10.1007/BF02289464}
}

@article{DeLathauwer2000,
	author    = {De Lathauwer, L. and De Moor, B. and Vandewalle, J.},
	title     = {A multilinear singular value decomposition},
	journal   = {SIAM J. Matrix Anal. Appl.},
	volume    = {21},
	number    = {4},
	pages     = {1253--1278},
	year      = {2000},
	doi       = {10.1137/S0895479898346995}
}

@article{Omberg2007,
	author    = {Omberg, Larsson and Golub, Gene H. and Alter, Orly},
	title     = {A tensor higher-order singular value decomposition for integrative analysis of {DNA} microarray data from different studies},
	journal   = {Proc. Natl. Acad. Sci. U.S.A.},
	volume    = {104},
	number    = {47},
	pages     = {18371--18376},
	year      = {2007},
	doi       = {10.1073/pnas.0709146104}
}

@article{Costantini2008,
	author    = {Costantini, Roberto and Sbaiz, Luciano and Susstrunk, Sabine},
	title     = {Higher Order {SVD} Analysis for Dynamic Texture Synthesis},
	journal   = {IEEE Trans. Image Process.},
	volume    = {17},
	pages     = {42--52},
	year      = {2008},
	doi       = {10.1109/TIP.2007.910956}
}

@inproceedings{Symeonidis2008,
	author    = {Symeonidis, Panagiotis and Nanopoulos, Alexandros and Manolopoulos, Yannis},
	title     = {Tag recommendations based on tensor dimensionality reduction},
	booktitle = {Proc. 2008 ACM Conf. Recommender Syst.},
	series    = {RecSys '08},
	pages     = {43--50},
	publisher = {ACM},
	year      = {2008},
	doi       = {10.1145/1454008.1454017}
}

@article{Kolda2009,
	author    = {Kolda, Tamara G. and Bader, Brett W.},
	title     = {Tensor Decompositions and Applications},
	journal   = {SIAM Rev.},
	volume    = {51},
	number    = {3},
	pages     = {455--500},
	year      = {2009},
	doi       = {10.1137/07070111X}
}

@article{Khoromskij2009,
	author    = {Khoromskij, B. N. and Khoromskaia, V.},
	title     = {Multigrid accelerated tensor approximation of function related multidimensional arrays},
	journal   = {SIAM J. Sci. Comput.},
	volume    = {31},
	number    = {4},
	pages     = {3002--3026},
	year      = {2009},
	doi       = {10.1137/080712793}
}

@article{Oseledets2009,
	author    = {Oseledets, I. V. and Tyrtyshnikov, E. E.},
	title     = {Breaking the curse of dimensionality, or how to use {SVD} in many dimensions},
	journal   = {SIAM J. Sci. Comput.},
	volume    = {31},
	number    = {5},
	pages     = {3744--3759},
	year      = {2009},
	doi       = {10.1137/090748330}
}

@article{elden_newtongrassmann_2009,
	title = {A Newton–Grassmann Method for Computing the Best Multilinear Rank-{\textbackslash}(r\_1,{\textbackslash} {\textbackslash}r\_2,{\textbackslash} {\textbackslash}r\_3){\textbackslash} Approximation of a Tensor},
	volume = {31},
	doi = {10.1137/070688316},
	pages = {248--271},
	number = {2},
	journal = {{SIAM} J. Matrix Anal. Appl.},
	author = {Eldén, Lars and Savas, Berkant},
	year = {2009}
}

@article{Grasedyck2010,
	author    = {Grasedyck, L.},
	title     = {Hierarchical singular value decomposition of tensors},
	journal   = {SIAM J. Matrix Anal. Appl.},
	volume    = {31},
	number    = {4},
	pages     = {2029--2054},
	year      = {2010},
	doi       = {10.1137/09076483X}
}

@article{Oseledets2011,
	author    = {Oseledets, I. V.},
	title     = {Tensor-train decomposition},
	journal   = {SIAM J. Sci. Comput.},
	volume    = {33},
	number    = {5},
	pages     = {2295--2317},
	year      = {2011},
	doi       = {10.1137/090752286}
}

@article{Halko2011,
	author    = {Halko, N. and Martinsson, P. G. and Tropp, J. A.},
	title     = {Finding structure with randomness: Probabilistic algorithms for constructing approximate matrix decompositions},
	journal   = {SIAM Rev.},
	volume    = {53},
	number    = {2},
	pages     = {217--288},
	year      = {2011},
	doi       = {10.1137/090771806}
}

@article{Vannieuwenhoven2012,
	author    = {Vannieuwenhoven, N. and Vandebril, R. and Meerbergen, K.},
	title     = {A new truncation strategy for the higher-order singular value decomposition},
	journal   = {SIAM J. Sci. Comput.},
	volume    = {34},
	number    = {2},
	pages     = {A1027--A1052},
	year      = {2012},
	doi       = {10.1137/11083671X}
}

@article{Grasedyck2013,
	author    = {Grasedyck, L. and Kressner, D. and Tobler, C.},
	title     = {A literature survey of low-rank tensor approximation techniques},
	journal   = {GAMM-Mitt.},
	volume    = {36},
	number    = {1},
	pages     = {53--78},
	year      = {2013},
	doi       = {10.1002/gamm.201310004}
}

@book{HornJohnson2013,
	author    = {Horn, R. A. and Johnson, C. R.},
	title     = {Matrix Analysis},
	edition   = {2nd},
	publisher = {Cambridge Univ. Press},
	year      = {2013},
	doi       = {10.1017/CBO9780511840371}
}

@article{Kazeev2013,
	author    = {Kazeev, Vladimir and Reichmann, Oleg and Schwab, Christoph},
	title     = {Low-rank tensor structure of linear diffusion operators in the {TT} and {QTT} formats},
	journal   = {Linear Algebra Appl.},
	volume    = {438},
	number    = {11},
	pages     = {4204--4221},
	year      = {2013},
	doi       = {10.1016/j.laa.2013.01.009}
}

@article{Dolgov2014,
	author    = {Dolgov, S. V. and Khoromskij, B. N. and Oseledets, I. V. and Savostyanov, D. V.},
	title     = {Computation of extreme eigenvalues in higher dimensions using block tensor train format},
	journal   = {Comput. Phys. Commun.},
	volume    = {185},
	number    = {4},
	pages     = {1207--1216},
	year      = {2014},
	doi       = {10.1016/j.cpc.2013.12.015}
}

@article{Bonizzoni2016,
	author    = {Bonizzoni, F. and Nobile, F. and Kressner, D.},
	title     = {Tensor train approximation of moment equations for elliptic equations with lognormal coefficient},
	journal   = {Comput. Methods Appl. Mech. Eng.},
	volume    = {308},
	pages     = {349--376},
	year      = {2016},
	doi       = {10.1016/j.cma.2016.05.007}
}

@article{Clarkson2017,
	author    = {Clarkson, Kenneth L. and Woodruff, David P.},
	title     = {Low-Rank Approximation and Regression in Input Sparsity Time},
	journal   = {J. ACM},
	volume    = {63},
	number    = {6},
	year      = {2017},
	doi       = {10.1145/3019134}
}

@article{Che2019,
	author    = {Che, M. and Wei, Y.},
	title     = {Randomized algorithms for the approximations of Tucker and the tensor train decompositions},
	journal   = {Adv. Comput. Math.},
	volume    = {45},
	number    = {1},
	pages     = {395--428},
	year      = {2019},
	doi       = {10.1007/s10444-018-9622-8}
}

@article{Che2020,
	author    = {Che, M. and Wei, Y. and Yan, H.},
	title     = {The computation for low multilinear rank approximations of tensors via power scheme and random projection},
	journal   = {SIAM J. Matrix Anal. Appl.},
	volume    = {41},
	number    = {2},
	pages     = {605--636},
	year      = {2020},
	doi       = {10.1137/19M1237016}
}

@article{Martinsson2020,
	author    = {Martinsson, P. G. and Tropp, J. A.},
	title     = {Randomized numerical linear algebra: Foundations and algorithms},
	journal   = {Acta Numer.},
	volume    = {29},
	pages     = {403--572},
	year      = {2020},
	doi       = {10.1017/S0962492920000070}
}

@article{AlDaas2023,
	author    = {Al Daas, H. and Ballard, G. and Cazeaux, P. and others},
	title     = {Randomized algorithms for rounding in the tensor-train format},
	journal   = {SIAM J. Sci. Comput.},
	volume    = {45},
	number    = {1},
	pages     = {A74--A95},
	year      = {2023},
	doi       = {10.1137/22M1480457}
}

@article{Q.xie2025,
	author  = {Xie, Q. and Wang, Z. and Wen, F. and He, J. and Truong, T.-K.},
	title   = {Coarray Tensor Train Decomposition for Bistatic {MIMO} Radar With Uniform Planar Array},
	journal = {IEEE Trans. Antennas Propag.},
	volume  = {73},
	number  = {8},
	pages   = {5310--5323},
	year    = {2025},
	doi     = {10.1109/TAP.2025.3498765}
}

@article{Che2026,
	author    = {Che, M. and Wei, Y. and Yan, H.},
	title     = {Efficient Randomized Algorithms for Computing an Approximation of the Tensor Train Decomposition},
	journal   = {J. Sci. Comput.},
	volume    = {107},
	number    = {2},
	year      = {2026},
	doi       = {10.1007/s10915-026-02187-2}
}

@article{Smilde1994,
	author = {Smilde, Age K. and Wang, Yongdong and Kowalski, Bruce R.},
	title = {Theory of medium-rank second-order calibration with restricted-Tucker models},
	journal = {J. Chemom.},
	volume = {8},
	number = {1},
	pages = {21-36},
	doi = {https://doi.org/10.1002/cem.1180080104},
	year = {1994}
}

@article{ishteva_best_2011,
	title = {Best Low Multilinear Rank Approximation of Higher-Order Tensors, Based on the Riemannian Trust-Region Scheme},
	volume = {32},
	doi = {10.1137/090764827},
	pages = {115--135},
	number = {1},
	journal = {{SIAM} J. Matrix Anal. Appl.},
	author = {Ishteva, Mariya and Absil, P.-A. and Van Huffel, Sabine and De Lathauwer, Lieven},
	year = {2011},
}

@article{savas_quasi-newton_2010,
	title = {Quasi-Newton Methods on Grassmannians and Multilinear Approximations of Tensors},
	volume = {32},
	doi = {10.1137/090763172},
	pages = {3352--3393},
	number = {6},
    journal = {{SIAM} J. Sci. Comput.},
	author = {Savas, Berkant and Lim, Lek-Heng},
	year = {2010},
}

@article{che_efficient_2025,
	title = {Efficient algorithms for Tucker decomposition via approximate matrix multiplication},
	volume = {51},
	issn = {1572-9044},
	doi = {10.1007/s10444-025-10232-0},
	pages = {20},
	number = {3},
	journal = {Adv. Comput. Math.},
	author = {Che, Maolin and Wei, Yimin and Yan, Hong},
	year = {2025},
}

@article{alger2026tuckertensortraintaylor,
	title   = {Tucker Tensor Train Taylor Series},
	author  = {Alger, Nick and Christierson, Blake and Chen, Peng and Ghattas, Omar},
	journal = {arXiv preprint arXiv:2603.21141},
	year    = {2026},
}

@article{shi_parallel_2023,
	title = {Parallel Algorithms for Computing the Tensor-Train Decomposition},
	volume = {45},
	doi = {10.1137/21M146079X},
	pages = {C101--C130},
	number = {3},
	journal = {{SIAM} J. Sci. Comput.},
	author = {Shi, Tianyi and Ruth, Maximilian and Townsend, Alex},
	year = {2023},
}

@article{de_lathauwer_best_2000,
	title = {On the Best Rank-1 and Rank-(R1 ,R2 ,. . .,{RN}) Approximation of Higher-Order Tensors},
	volume = {21},
	doi = {10.1137/S0895479898346995},
	pages = {1324--1342},
	number = {4},
	journal = {{SIAM} J. Matrix Anal. Appl.},
	author = {De Lathauwer, Lieven and De Moor, Bart and Vandewalle, Joos},
	year = {2000},
}

@inbook{pearce_randomized_2026,
	location = {Cham},
	title = {Randomized Algorithms for Low-Rank Matrix and Tensor Decompositions},
	isbn = {978-3-032-33428-2},
	doi = {10.1007/978-3-032-33428-2_7},
	pages = {197--252},
	booktitle = {Numerical Analysis and Scientific Computing: an Anthology: Dedicated to the 50th Anniversary of the Woudschoten Conference},
	publisher = {Springer Nature Switzerland},
	author = {Pearce, Katherine J. and Martinsson, Per-Gunnar},
	editor = {Koren, Barry and Roose, Dirk},
	year = {2026},
}

@article{minster_randomized_2020,
	title = {Randomized Algorithms for Low-Rank Tensor Decompositions in the Tucker Format},
	volume = {2},
	doi = {10.1137/19M1261043},
	pages = {189--215},
	number = {1},
	journal = {{SIAM} J. Math. Data Sci.},
	author = {Minster, Rachel and Saibaba, Arvind K. and Kilmer, Misha E.},
	year = {2020},
}

@article{sun_low_rank_2020,
	title = {Low-Rank Tucker Approximation of a Tensor from Streaming Data},
	volume = {2},
	doi = {10.1137/19M1257718},
	pages = {1123--1150},
	number = {4},
	journal = {{SIAM} J. Math. Data Sci.},
	author = {Sun, Yiming and Guo, Yang and Luo, Charlene and Tropp, Joel and Udell, Madeleine},
	year = {2020},
}

@article{huber_randomized_2017,
	location = {Cham},
	title = {A Randomized Tensor Train Singular Value Decomposition},
	isbn = {978-3-319-69802-1},
	doi = {10.1007/978-3-319-69802-1_9},
	pages = {261--290},
	booktitle = {Compressed Sens. Its Appl.: Second Int. {MATHEON} Conf. 2015},
	publisher = {Springer International Publishing},
	author = {Huber, Benjamin and Schneider, Reinhold and Wolf, Sebastian},
	editor = {Boche, Holger and Caire, Giuseppe and Calderbank, Robert and März, Maximilian and Kutyniok, Gitta and Mathar, Rudolf},
	year = {2017},
}

@book{GuptaNagar2000,
	author    = {Gupta, Arjun K. and Nagar, D. K.},
	title     = {Matrix Variate Distributions},
	publisher = {Chapman and Hall/CRC},
	address   = {Boca Raton},
	year      = {2000},
	doi       = {10.1201/9780203749289}
}
